\documentclass[11pt,a4paper]{article}
\usepackage[T1]{fontenc}
\usepackage{lmodern}
\usepackage[margin=22.5mm,top=20mm,bottom=18mm,headheight=14pt]{geometry}
\usepackage{amsmath,amssymb,amsthm}
\usepackage{microtype,fancyhdr}
\usepackage{hyperref}
\hypersetup{
  hidelinks,
  pdftitle={First-order expansion of solutions in periodic Hamilton–Jacobi homogenization},
  pdfauthor={Kai Qin}
}
\newcommand{\R}{\mathbb R}\newcommand{\T}{\mathbb T}\newcommand{\Z}{\mathbb Z}\newcommand{\N}{\mathbb N}
\newcommand{\e}{\varepsilon}\newcommand{\dd}{\,\mathrm d}
\newcommand{\Lip}{\operatorname{Lip}}\newcommand{\dist}{\operatorname{dist}}\newcommand{\osc}{\operatorname{osc}}

\newcounter{workedexample}
\newcommand{\examplehead}[1]{\par\addvspace{.7\baselineskip}\refstepcounter{workedexample}\noindent\textbf{Example~\theworkedexample\ (#1).}\par\nobreak}
\newcommand{\examplemodel}{\noindent\textbf{Model.}\enspace}
\newcommand{\exampleconclusion}{\par\smallskip\noindent\textbf{Conclusion.}\enspace}
\newenvironment{exampleproof}{\begin{proof}[\normalfont\bfseries Proof]}{\end{proof}}

\newtheorem{theorem}{Theorem}[section]
\newtheorem{proposition}[theorem]{Proposition}
\newtheorem{lemma}[theorem]{Lemma}
\newtheorem{corollary}[theorem]{Corollary}
\numberwithin{equation}{section}
\title{\bfseries First-order expansion of solutions\\[2pt]
  in periodic Hamilton--Jacobi homogenization}
\author{Kai Qin}
\date{December 14, 2026}

\begin{document}
\maketitle
\begin{abstract}\noindent
In periodic Hamilton--Jacobi homogenization, we identify all limits of the waveforms \(W^\e(a)=(u^\e-u)(x+\e a,t)/\e\) for each limiting phase. At spatial differentiability points of the effective solution \(u\), the limits for Lipschitz data are bounded, possibly nonperiodic solutions of the corresponding cell problem. They are periodic correctors if the data are \(C^1\) or locally semiconcave near the minimizing starts. We estimate the distance from \(W^\e\) to the limit set and bound its residual in the cell equation.
\end{abstract}
{\small\tableofcontents}
\par\vfill
\noindent\rule{.32\textwidth}{.4pt}\par
{\footnotesize\noindent Qiuzhen College, Tsinghua University, Beijing 100084\par
\noindent\textit{Email address:} \href{mailto:qin-j21@mails.tsinghua.edu.cn}{\nolinkurl{qin-j21@mails.tsinghua.edu.cn}}\par}
\clearpage
\section{Introduction}
Let \(H\in C^2(\T^n\times\R^n)\) satisfy \(H_{pp}(y,p)>0\) and \(\min_y H(y,p)/|p|\to\infty\) as \(|p|\to\infty\). For a globally Lipschitz datum \(g:\R^n\to\R\), let \(u^\e,u\) be the viscosity solutions of
\[
 u_t^\e+H(x/\e,Du^\e)=0,\qquad u_t+h(Du)=0,\qquad
 u^\e(\cdot,0)=u(\cdot,0)=g.
\]

Fix \(x\in\R^n\) and \(t>0\). We study the waveform of the first-order error at \((x,t)\),
\begin{equation}\label{observation}
 W^\e(a)=\frac{u^\e(x+\e a,t)-u(x+\e a,t)}{\e},\qquad a\in\R^n .
\end{equation}
For \(t+\e s>0\), we also use the space-time increments centered at \(u(x,t)\),
\[
 U^\e(a,s)=\frac{u^\e(x+\e a,t+\e s)-u(x,t)}{\e},\qquad
 \bar U^\e(a,s)=\frac{u(x+\e a,t+\e s)-u(x,t)}{\e}.
\]
At the observation time they satisfy
\[
 U^\e(a,0)=W^\e(a)+\bar U^\e(a,0).
\]
If \(p=D_xu(x,t)\) exists, then \(\bar U^\e(a,0)=p\cdot a+o(1)\) locally uniformly in \(a\) as \(\e\to0^+\). At a point of spatial nondifferentiability, \(\bar U^\e(a,0)\) records the rescaled increment of \(u(\cdot,t)\) in each direction at scale \(\e\).

For each \(p\in\R^n\), \(h(p)\) is the unique level at which the cell equation has a solution on \(\T^n\). We write
\[
 \begin{aligned}
 C_p&=\{v\in C(\T^n): H(y,p+Dv)=h(p),\ y\in\T^n\},\\
 S_p&=\{v\in C_b(\R^n): H(y,p+Dv)=h(p),\ y\in\R^n\}.
 \end{aligned}
\]
The equations are understood in the viscosity sense. We call the members of \(C_p\) correctors at \(p\) and identify them with their periodic lifts to \(\R^n\). Coercivity makes the members of \(S_p\) Lipschitz. For \(v\in C_p\), its height and its normalized corrector are
\[
 c(v)=\min_{y\in\T^n}v(y),\qquad \widehat v(y)=v(y)-c(v).
\]

The homogenization estimate of Tran and Yu \cite{TY} gives \(\|W^\e\|_{L^\infty(\R^n)}=O(1)\) as \(\e\to0^+\). Even when \(p=D_xu(x,t)\) exists, there need not be a periodic corrector \(v\in C_p\) and shifts \(b_\e\in\R^n\) such that \(W^\e(a)-v(a+b_\e)\to0\) locally uniformly in \(a\). In Example~\ref{eg-aperiodic} the limiting waveform has no nonzero period. Which functions can occur as limits of \(W^\e\)?

Write \([y]\) for the class of \(y\) in \(\T^n=\R^n/\Z^n\). The phase at \(x\) is \(\theta_\e=[x/\e]\), and the phase at \(x+\e a\) is \(\theta_\e+a\). A phase \(\theta\) is \emph{attainable at \(x\)} if \(\theta_{\e_j}\to\theta\) for some \(\e_j\to0^+\). Its set of limiting waveforms is
\[
 \mathcal W_\theta=\{W:\ \exists\,\e_j\to0^+,\quad
       \theta_{\e_j}\to\theta,\quad
       W^{\e_j}\to W\ \text{locally uniformly in }a\}.
\]
In Example~\ref{eg-terminal}, \(\mathcal W_0=\{W_0\}\) and \(\mathcal W_\eta=\{W_\eta\}\) for \(\eta=(1/2,0)\), with \(W_\eta\ne W_0(\eta+\cdot)\). For any integer \(m\ge2\), Examples~\ref{eg-startheight} and~\ref{eg-startshape} both give \(|\mathcal W_0|=m\). The \(m\) limits have distinct heights in the first example and distinct normalized shapes in the second. Example~\ref{eg-slope} gives \(|\mathcal W_0|=+\infty\).

For \(v\in S_p\), the notation \(v(\theta+a)\) uses a lift of \(\theta\) to \(\R^n\). Since \(v(\cdot+k)\in S_p\) for \(k\in\Z^n\), the family of translates so obtained is independent of the lift.

We call \((x,t)\) a shock when \(u(\cdot,t)\) is not differentiable at \(x\). Theorem~\ref{waveforms} gives the form of one subsequential limit, both at a differentiability point and at a shock. Theorem~\ref{choice} identifies the limit set at a given phase by sampling the rescaled action. Theorem~\ref{cell-distance} estimates the distance to cell solutions or their lower envelopes along sequences approaching a given phase. Theorem~\ref{cell-error} bounds the waveform residual in the cell equation at a differentiability point.

Let \(L(y,q)=\sup_p\{p\cdot q-H(y,p)\}\) and \(\beta(q)=\sup_p\{p\cdot q-h(p)\}\). For \(\tau>0\) define the two-point action
\[
 A_\tau(Y,X)=\min_{\gamma(0)=Y,\,\gamma(\tau)=X}\int_0^\tau L(\gamma(r),\dot\gamma(r))\dd r ,
\]
over absolutely continuous curves in \(\R^n\). Write \(q_z=(x-z)/t\) for the mean velocity from \(z\) to the fixed endpoint \((x,t)\). The value formulas are
\begin{equation}\label{values}
 \begin{aligned}
 u^\e(x,t)&=\min_z\{g(z)+\e A_{t/\e}(z/\e,x/\e)\},\\
 u(x,t)&=\min_z\big\{g(z)+t\beta(q_z)\big\},\qquad
 M=\operatorname*{arg\,min}_z\big\{g(z)+t\beta(q_z)\big\}.
 \end{aligned}
\end{equation}
The set \(M\) of effective minimizing starts is compact. A minimizing start \(z_\e\) for \(u^\e(x,t)\) can lie outside \(M\), even though \(\dist(z_\e,M)\to0\) as \(\e\to0^+\).

\subsection{Representation of a limiting waveform}

At fixed \(t>0\), let \(x\) be the terminal point, \(z\) the starting point and \(\e>0\) the scale. The \emph{initial data cost} \(G\) is the effective objective minus its minimum, and the \emph{running cost} \(R\) is the difference between microscopic and effective actions. In units of \(\e\), these are
\begin{equation}\label{costs}
 \begin{aligned}
 G(x,z,\e)
   &=\frac{g(z)+t\beta((x-z)/t)-u(x,t)}{\e},\\
 R(x,z,\e)
   &=A_{t/\e}\!\left(\frac{z}{\e},\frac{x}{\e}\right)
        -\frac{t}{\e}\,\beta\!\left(\frac{x-z}{t}\right).
 \end{aligned}
\end{equation}
By \eqref{values}, \(\min_z G(x,z,\e)=0\), and the waveform \eqref{observation} satisfies
\begin{equation}\label{identity}
 W^\e(a)=\min_z\{G(x+\e a,z,\e)+R(x+\e a,z,\e)\}.
\end{equation}
Fix a sequence \(\e_j\to0^+\) with \([x/\e_j]\to\theta\).

\begin{theorem}\label{waveforms}
The sequence \((W^{\e_j})\) is relatively compact for locally uniform convergence. Along any convergent subsequence, write \(W^{\e_j}\to W\).

\smallskip\noindent\textup{\bfseries (i) Lipschitz data.}\enspace
Let \(\mathcal D\) be the set of all finite joint limit points along this subsequence of
\[
 \left(z_j,\ G(x+\e_j a,z_j,\e_j)+\bar U^{\e_j}(a,0),\
             R(x+\e_j a,z_j,\e_j)\right),
\]
where the starts \(z_j\in\R^n\) vary and the last two entries converge locally uniformly in \(a\). The first coordinates in \(\mathcal D\) form \(M\), and
\begin{equation}\label{liplimit}
 W(a)=\min_{(z,G_*,R_*)\in\mathcal D}\{G_*(a)+R_*(a)\}
                   -\min_{(z,G_*,R_*)\in\mathcal D}G_*(a).
\end{equation}
If \(p=D_xu(x,t)\) exists, then
\begin{equation}\label{entire}
 W(\cdot-\theta)\in S_p,\qquad
 H(\theta+a,p+D_a W)=h(p)\quad\text{in }\R^n .
\end{equation}

\smallskip\noindent\textup{\bfseries (ii) \(C^1\) or locally semiconcave data near \(M\).}\enspace
Let \(P=\bigcup_{z\in M}D^+g(z)\), where \(p\in D^+g(z)\) means \(g(z+d)\le g(z)+p\cdot d+o(|d|)\) as \(d\to0\). For \(C^1\) data, \(P=\{Dg(z):z\in M\}\). There are periodic correctors \(v_p\in C_p\), \(p\in P\), such that
\begin{equation}\label{envelope}
 W(a)=\min_{p\in P}\{p\cdot a+v_p(\theta+a)\}
                         -\min_{p\in P}p\cdot a .
\end{equation}
The second minimum is the spatial tangent of \(u\) at \((x,t)\). Spatial differentiability is equivalent to \(P=\{p\}\), in which case \(D_xu(x,t)=p\) and \(W^{\e_j}\to v_p(\theta+\cdot)\).
\end{theorem}

At a differentiability point in \textup{(ii)}, the limit has height \(c(v_p)\) and normalized waveform \(\widehat v_p(\theta+\cdot)\). Example~\ref{smooth} gives two smooth data for the same Hamiltonian. As the scales vary, one gives an interval of heights at fixed shape and the other a continuum of normalized shapes at fixed height. At a shock, different momenta can attain the two minima in \eqref{envelope}.

\subsection{Identifying all limiting waveforms}

At integer duration \(N=t/\e\), the phase at \(x\) is \([Nx/t]\). To prescribe a terminal phase \(\eta\in\T^n\) at the same macroscopic point, translate both microscopic endpoints together. The resulting endpoint trace and the physical waveform satisfy
\begin{equation}\label{endpoint-function}
 \begin{aligned}
 b^\e(x,\eta)&=\min_z\left\{\frac{g(z)-u(x,t)}{\e}
       +A_{t/\e}\!\left(\eta+\frac{z-x}{\e},\eta\right)\right\},\\
 W^\e(a)&=b^\e(x+\e a,\theta_\e+a).
 \end{aligned}
\end{equation}
Changing the lift of \(\eta\) translates both endpoints by an integer vector and leaves the action unchanged.

\begin{theorem}\label{choice}
Fix an attainable phase \(\theta\). The set \(\mathcal W_\theta\) is nonempty and compact. In \textup{(i)} and \textup{(ii)}, \(N,N_j\) are positive integers, \(N_j\to\infty\), and limits in \(a\) are locally uniform.
\par\nopagebreak[4]\smallskip\noindent\textup{\bfseries (i) Lipschitz data.}\enspace
One has
\begin{equation}\label{all-lip-test}
 \mathcal W_\theta=\bigcup_{s\in[0,1]}
 \left\{W:\ [(N_j+s)x/t]\to\theta,\quad
            W^{\,t/(N_j+s)}\to W\ \text{for some }(N_j)\right\}.
\end{equation}
At a single limiting phase \(\mathcal W_\theta\) can have any prescribed positive finite cardinality.

\smallskip\noindent\textup{\bfseries (ii) \(C^1\) or locally semiconcave data near \(M\).}\enspace
At integer durations, prescribing the terminal phase \(\theta+a\) gives
\begin{equation}\label{integer-set}
 \mathcal W_\theta=\bigl\{W:\ b^{\e_j}(x+\e_j a,\theta+a)\to W(a)
                   \text{ for some }\e_j=t/N_j\bigr\}.
\end{equation}
The set \(\mathcal W_\theta\) is connected. It is either a singleton or has the cardinality of the continuum. If \(p=D_xu(x,t)\) exists, then
\begin{equation}\label{integer-trace}
 \mathcal W_\theta
 =\left\{v(\theta+\cdot):\ v\in C_p,\quad
 \liminf_{N\to\infty}\max_{\eta\in\T^n}|b^{t/N}(x,\eta)-v(\eta)|=0\right\}.
\end{equation}
\end{theorem}

In Example~\ref{eg-lipselection}, varying \(s\) in \eqref{all-lip-test} gives a continuous family of shapes for one Lipschitz datum. In Example~\ref{eg-smoothselection}, the corner of the limiting corrector moves continuously with the slope of the smooth initial data.

\subsection{Distance to the limit set}

Write \(\|f\|_A=\sup_{|a|\le A}|f(a)|\).

\begin{theorem}\label{cell-distance}
Let \(\e_j\to0^+\) with \(\theta_{\e_j}\to\theta\), and fix \(A>0\).

\noindent\textup{\bfseries (i) Lipschitz data.}\enspace
Given \(\delta>0\), for all sufficiently large \(j\) there are finitely many momenta \(p_i\in\bigcup_{z\in M}\partial\beta(q_z)\) and functions \(v_i\in S_{p_i}\) such that
\begin{equation}\label{shock-comparison}
 \sup_{|a|\le A}\left|
 U^{\e_j}(a,0)
 -\min_i\{p_i\cdot a+v_i(\theta+a)\}\right|<\delta .
\end{equation}
If \(p=D_xu(x,t)\) exists, all \(p_i\) can be taken equal to \(p\), and
\begin{equation}\label{distance-cell}
 \inf_{v\in S_p}\|W^{\e_j}-v(\theta+\cdot)\|_A\longrightarrow0 .
\end{equation}

\smallskip\noindent\textup{\bfseries (ii) \(C^1\) or locally semiconcave data near \(M\).}\enspace
At every target point,
\begin{equation}\label{distance-regular}
 \inf_{W\in\mathcal W_\theta}\|W^{\e_j}-W\|_A\longrightarrow0 .
\end{equation}
At a differentiability point, \(\mathcal W_\theta\) consists of the translates of periodic correctors in \eqref{integer-trace}. At a shock, \eqref{integer-set} gives the limit set and each member has the form \eqref{envelope}.

For each \(A,\delta>0\), there is \(r>0\) such that the corresponding error is less than \(\delta\) whenever
\begin{equation}\label{phase-uniform}
 0<\e<r,\qquad \dist_{\T^n}(\theta_\e,\theta)<r,
 \qquad \theta\text{ attainable at }x .
\end{equation}
The radius \(r\) depends only on \(H,g,x,t,A,\delta\).
\end{theorem}

In Example~\ref{eg-periodic-envelopes} every minimizing start has the same momentum \(p\), even when \(M\) is a segment. If finite minima of correctors in \(C_p\) replace \(S_p\) in \eqref{distance-cell}, the distance tends to the positive constant in \eqref{periodic-envelope-gap}. In Example~\ref{eg-shock} the shock waveform can be computed up to \(O_A(\e)\) at each scale. Its phase-zero limit has positive distance on \(B_2\) from the bounded cell solutions at any fixed momentum, with a lower bound uniform in the momentum.

In Example~\ref{eg-logarithm}, \(g\in C^1(\R)\) and \(\mathcal W_0=\{v\}\) at \((x,t)=(0,1)\). For each fixed \(A>0\), the distance in \eqref{distance-regular} satisfies
\[
 \|W^\e-v\|_A\asymp_A-\frac{1}{\log\e}
 \qquad(\e\to0^+).
\]

\subsection{Residual in the cell equation}

Suppose \(p=D_xu(x,t)\) exists. For \(r>0\), set
\[
 \omega_x(r)=\operatorname*{ess\,sup}_{y\in B_r(x)}|D_xu(y,t)-p|,
 \qquad
 \omega_t(r)=\sup_{0<|s|\le\min\{r,t/2\}}
       \frac{|u(x,t+s)-u(x,t)+s h(p)|}{|s|}.
\]
The residual \(\operatorname{Res}_{\e,A}(W^\e)\) is the least \(d\ge0\) such that
\(h(p)-d\le H(\theta_\e+a,p+D_aW^\e)\le h(p)+d\) in \(B_A\) in the viscosity sense.

\begin{theorem}\label{cell-error}
Let \(A>0\). In \textup{(i)} and \textup{(ii)}, \(C=C(H,\|Dg\|_{L^\infty(\R^n)})\) is independent of \(x,t,A,\e\).

\noindent\textup{\bfseries (i) Finite-scale bound.}\enspace
For every \(\e>0\),
\begin{equation}\label{res-tangent}
 \operatorname{Res}_{\e,A}(W^\e)
 \le C\omega_x(A\e)+\omega_t\!\left(\sqrt{t(1+A)\e}\right)
       +C\sqrt{\frac{(1+A)\e}{t}} .
\end{equation}

\smallskip\noindent\textup{\bfseries (ii) Vanishing residual.}\enspace
For fixed \(A\),
\[
 \lim_{r\downarrow0}\omega_t(r)=0,\qquad
 \limsup_{\e\to0^+}\operatorname{Res}_{\e,A}(W^\e)
       \le C\lim_{r\downarrow0}\omega_x(r).
\]
In particular, \(\omega_x(r)\to0\) implies \(\operatorname{Res}_{\e,A}(W^\e)\to0\).

\smallskip\noindent\textup{\bfseries (iii) Power rates.}\enspace
Suppose \(u(\cdot,t)\) is \(C^{1,\gamma}\) near \(x\) and \(u(x,\cdot)\) is \(C^{1,\alpha}\) near \(t\), where \(0<\gamma,\alpha\le1\). Then
\begin{equation}\label{res-wave}
 \operatorname{Res}_{\e,A}(W^\e)
     =O\!\left(\e^{\min\{\gamma,\alpha/(1+\alpha)\}}\right)
         \qquad(\e\to0^+).
\end{equation}
In particular, if \(u\) is jointly \(C^2\) near \((x,t)\), then \(\operatorname{Res}_{\e,A}(W^\e)=O(\sqrt{\e})\).
\end{theorem}

For the one-dimensional Lipschitz datum in Example~\ref{eg-residual}, \(D_xu(0,t)=0\) for every \(t>0\). At each of these points,
\[
 W^\e\longrightarrow v\in C_0\quad\text{locally uniformly},\qquad
 \liminf_{\e\to0^+}\operatorname{Res}_{\e,1}(W^\e)\ge\tfrac12 .
\]

\section{Running cost and waveform compactness}\label{actionsection}

\subsection{Action and running cost estimates}

\begin{lemma}[Bounds for minimizing curves]\label{path-estimates}
Let \(|X-Y|\le D\tau\), \(\tau>0\), and let \(\gamma:[0,\tau]\to\R^n\) minimize \(A_\tau(Y,X)\). Its energy
\[
 e(\gamma)=H\bigl(\gamma(r),L_q(\gamma(r),\dot\gamma(r))\bigr),
 \qquad 0<r<\tau,
\]
is independent of \(r\), and
\[
 \|\dot\gamma\|_{L^\infty(0,\tau)}+\|L_q(\gamma,\dot\gamma)\|_{L^\infty(0,\tau)}\le C_D ,
\]
where \(C_D\) depends only on \(H,D\).
\end{lemma}

\begin{proof}
Comparison with the straight path gives
\[
 \frac1\tau\int_0^\tau L(\gamma,\dot\gamma)\dd r
 \le\max_{y\in\T^n,\,|q|\le D}L(y,q).
\]
Superlinearity bounds \(|\dot\gamma|\) at some time. The Euler--Lagrange equation makes \(L_q\cdot\dot\gamma-L\) constant along \(\gamma\). By Legendre duality this constant is \(e(\gamma)\). Evaluating it at that time gives the energy bound. Coercivity of \(H\) then bounds \(L_q\), and the identity \(\dot\gamma=H_p(\gamma,L_q)\) bounds the speed.
\end{proof}

\begin{lemma}[Endpoint and duration estimates]\label{action-variation}
Let \(|X-Y|\le D\tau\). If \(\tau\ge1\) and \(|X+\delta_2-Y-\delta_1|\le D\tau\), then
\[
 |A_\tau(Y+\delta_1,X+\delta_2)-A_\tau(Y,X)|
 \le C_D\bigl(|\delta_1|+|\delta_2|\bigr).
\]
If \(\tau>0\) and \(|\tau'-\tau|\le\tau/2\), then for every minimizer \(\gamma\) of \(A_\tau(Y,X)\),
\begin{equation}\label{action-rescale}
 A_{\tau'}(Y,X)-A_\tau(Y,X)
 \le -(\tau'-\tau)e(\gamma)+C_D(\tau'-\tau)^2/\tau .
\end{equation}
\end{lemma}

\begin{proof}
Let \(\gamma:[0,\tau]\to\R^n\) minimize \(A_\tau(Y,X)\). For \(\tau\ge1\) and time \(r\in[0,\tau]\), define
\[
 \widetilde\gamma(r)=
 \begin{cases}
 \gamma(r)+(1-2r)\delta_1, & 0\le r\le 1/2,\\
 \gamma(r), & 1/2\le r\le\tau-1/2,\\
 \gamma(r)+(1-2(\tau-r))\delta_2, & \tau-1/2\le r\le\tau .
 \end{cases}
\]
The pieces agree at the joins, and \(\widetilde\gamma(0)=Y+\delta_1\), \(\widetilde\gamma(\tau)=X+\delta_2\). If \(|\delta_1|+|\delta_2|\le1\), Lemma~\ref{path-estimates} bounds the speeds of both paths. They differ only on the first and last half units, where the Lipschitz bound for \(L\) on that velocity range gives
\[
 A_\tau(Y+\delta_1,X+\delta_2)-A_\tau(Y,X)
 \le \int_0^\tau \big[L(\widetilde\gamma,\dot{\widetilde\gamma})-
                         L(\gamma,\dot\gamma)\big]\dd r
 \le C_D\big(|\delta_1|+|\delta_2|\big).
\]
Starting at a minimizer for the perturbed endpoints gives the reverse bound. For larger shifts, subdivide the straight segment between the two endpoint pairs. The displacement bound holds along the segment.

For the duration estimate set \(\lambda=\tau'/\tau\) and define the path \(\gamma_\lambda:[0,\tau']\to\R^n\) by
\[
 \gamma_\lambda(s)=\gamma(s/\lambda),\qquad
 \dot\gamma_\lambda(s)=\lambda^{-1}\dot\gamma(s/\lambda),\qquad
 \gamma_\lambda(0)=Y,\quad \gamma_\lambda(\tau')=X .
\]
The change of variables \(s=\lambda r\) gives the action
\[
 F(\lambda)=\int_0^\tau \lambda L\big(\gamma(r),\dot\gamma(r)/\lambda\big)\dd r ,
 \qquad A_{\tau'}(Y,X)\le F(\lambda),\quad A_\tau(Y,X)=F(1).
\]
We have \(F'(1)=\int_0^\tau (L-L_q\cdot\dot\gamma)\dd r=-\tau e(\gamma)\). The speed bound gives \(|F''(\lambda)|\le C_D\tau\) on \([1/2,3/2]\). Taylor's formula yields \eqref{action-rescale}.
\end{proof}

The cell equation gives \(\min_y H(y,p)\le h(p)\le\max_y H(y,p)\). Thus \(\beta=h^*\) is finite, locally Lipschitz and superlinear.

\begin{lemma}[Effective action estimate]\label{effective-action}
If \(\tau\ge1\) and \(|X-Y|\le D\tau\), then
\begin{equation}\label{action-defect}
 \left|A_\tau(Y,X)-\tau\beta\!\left(\frac{X-Y}{\tau}\right)\right|\le C_D .
\end{equation}
\end{lemma}

\begin{proof}
For \(Y=0\), apply (3.8) of Tran and Yu, using their quadratic-growth reduction at large momenta if needed. Translate \(Y\) into a unit cell by periodicity. Lemma~\ref{action-variation} then bounds the cost of moving the pair to \((0,X-Y)\) by \(C_D\).
\end{proof}

\begin{lemma}[Change of scale at fixed microscopic endpoints]\label{scale-change}
Fix \(t>0\) and \(D,S<\infty\). For all sufficiently small \(\e>0\), if \(\e'>0\), \(|x-z|\le Dt\), and \(|t/\e'-t/\e|\le S\), then
\begin{equation}\label{scale-match}
 \left|R(x,z,\e')-R\!\left(\frac{\e}{\e'}x,\frac{\e}{\e'}z,\e\right)\right|
 \le C_D\left|\frac{t}{\e'}-\frac{t}{\e}\right|\sqrt{\frac{\e}{t}} .
\end{equation}
\end{lemma}

\begin{proof}
Fix the microscopic endpoints \(Y,X\). Reparametrizing the same minimizer at duration \(r\) to durations \(r+\delta\) and \(r-\delta\) cancels the linear terms in \eqref{action-rescale}, giving
\begin{equation}\label{duration-curvature}
 A_{r+\delta}(Y,X)+A_{r-\delta}(Y,X)-2A_r(Y,X)
 \le C_D\delta^2/r,\qquad |\delta|\le r/2,\quad |X-Y|\le Dr .
\end{equation}
By convexity of \(r\mapsto r\beta((X-Y)/r)\), the defect \(F(r)=A_r(Y,X)-r\beta((X-Y)/r)\) satisfies
\[
 F(r+\delta)+F(r-\delta)-2F(r)
 \le A_{r+\delta}(Y,X)+A_{r-\delta}(Y,X)-2A_r(Y,X)
 \le C_D\delta^2/r .
\]
Set \(r_\pm=\tau\pm\sqrt{\tau}\) and \(I=[r_-,r_+]\). If \(|X-Y|\le D\tau\), then \(|X-Y|\le 2Dr\) on \(I\) for large \(\tau\). Define
\[
 \widetilde F(r)=F(r)-C_{2D}\frac{(r-\tau)^2}{\tau}.
\]
For \(r\pm\delta\in I\) the second difference satisfies
\[
 \widetilde F(r+\delta)+\widetilde F(r-\delta)-2\widetilde F(r)
 \le C_{2D}\frac{\delta^2}{r}-2C_{2D}\frac{\delta^2}{\tau}\le0 .
\]
Thus \(\widetilde F\) is concave on \(I\). By \eqref{action-defect}, \(\osc_I \widetilde F\le 2\|F\|_{L^\infty(I)}+C_{2D}\le 3C_{2D}\).

For \(\tau-\tfrac12\sqrt{\tau}\le r<s\le\tau+\tfrac12\sqrt{\tau}\), concavity gives
\[
 -\frac{2\osc_I \widetilde F}{\sqrt{\tau}}
 \le \frac{\widetilde F(r_+)-\widetilde F(s)}{r_+-s}
 \le \frac{\widetilde F(s)-\widetilde F(r)}{s-r}
 \le \frac{\widetilde F(r)-\widetilde F(r_-)}{r-r_-}
 \le \frac{2\osc_I \widetilde F}{\sqrt{\tau}} .
\]
For \(|\tau'-\tau|\le S\) and large \(\tau\), both \(\tau\) and \(\tau'\) lie in this middle interval. Consequently
\[
 |F(\tau')-F(\tau)|
 \le |\widetilde F(\tau')-\widetilde F(\tau)|+C_{2D}\frac{(\tau'-\tau)^2}{\tau}
 \le C_D\frac{|\tau'-\tau|}{\sqrt{\tau}}.
\]
In \eqref{scale-match} the two costs are \(F(\tau')\) and \(F(\tau)\) for \(Y=z/\e'\), \(X=x/\e'\), \(\tau=t/\e\), and \(\tau'=t/\e'\).
\end{proof}

\begin{lemma}[Bounds for the running cost]\label{action-scale}
Fix \(t>0\). For \(i\in\Z^n\), \(R(x+\e i,z+\e i,\e)=R(x,z,\e)\). If \(0<\e\le t\) and \(\max\{|x-z|,|x'-z'|\}\le Dt\), then
\begin{equation}\label{bounds}
 \begin{aligned}
 |R(x,z,\e)|&\le C_D,\\
 |R(x',z',\e)-R(x,z,\e)|
   &\le \frac{C_D}{\e}\bigl(|x'-x|+|z'-z|\bigr).
 \end{aligned}
\end{equation}
\end{lemma}

\begin{proof}
The periodicity follows by translating both action endpoints by \(i\in\Z^n\). The first bound in \eqref{bounds} is \eqref{action-defect} at duration \(t/\e\). The second follows from Lemma~\ref{action-variation} and local Lipschitz continuity of \(\beta\).
\end{proof}

\subsection{Relative compactness of the waveforms}\label{waveform-compactness-section}

At the fixed observation \((x,t)\), the definitions \eqref{costs} and the value formulas \eqref{values} give
\begin{equation}\label{effective-cost-recall}
 G(x+\e a,z,\e)\ge0,\qquad
 \min_z G(x+\e a,z,\e)=0,\qquad
 G(x,z,\e)=0\ \Longleftrightarrow\ z\in M .
\end{equation}

\begin{lemma}[Localization of minimizing starts]\label{start-localization}
Fix \(A>0\), \(|a|\le A\) and \(0<\e\le t\). Let \(z_0\) be any effective minimizing start and \(z_1\) any microscopic minimizing start, so that
\[
 z_0\in\operatorname*{arg\,min}_z G(x+\e a,z,\e),\qquad
 z_1\in\operatorname*{arg\,min}_z\{G(x+\e a,z,\e)+R(x+\e a,z,\e)\}.
\]
Then
\begin{equation}\label{localize}
 0\le G(x,z_i,\e)\le C_A,\qquad i=0,1 .
\end{equation}
In particular, \(\dist(z_i,M)\to0\) as \(\e\to0^+\), uniformly in \(|a|\le A\) and in both choices of start.
\end{lemma}

\begin{proof}
Since \(G(x+\e a,z_0,\e)=0\), testing the microscopic minimum at \(z_0\) gives
\[
 0\le G(x+\e a,z_1,\e)
 \le R(x+\e a,z_0,\e)-R(x+\e a,z_1,\e)\le C .
\]
Here \eqref{bounds} applies since superlinearity and the constant path give \(|x+\e a-z_i|\le Ct\).

For fixed \(z_i\), \(G(x+\e a,z_i,\e)\) is \(C_A\)-Lipschitz in \(a\) on \(B_A\) by \eqref{costs}, local Lipschitz continuity of \(\beta\), and \(\Lip u(\cdot,t)\le\Lip g\). Thus \(G(x,z_i,\e)\le G(x+\e a,z_i,\e)+C_A|a|\). The fixed coercive gap \(\e G(x,\cdot,\e)\) has zero set \(M\), which gives uniform localization.
\end{proof}

\begin{proposition}[Compactness of the physical waveforms]\label{waveform-compactness}
The functions \(W^\e\) are uniformly bounded and equi-Lipschitz on each \(B_A\) for all sufficiently small \(\e\). In particular, \((W^{\e_j})\) is relatively compact for locally uniform convergence along each sequence \(\e_j\to0^+\).
\end{proposition}

\begin{proof}
\textup{\bfseries (i) Uniform bound.}\enspace
With \(z_0,z_1\) as in Lemma~\ref{start-localization}, \eqref{identity} gives
\[
 R(x+\e a,z_1,\e)\le W^\e(a)\le R(x+\e a,z_0,\e).
\]
The two mean velocities are bounded, so \eqref{bounds} gives \(|W^\e(a)|\le C_A\).

\smallskip\noindent\textup{\bfseries (ii) Lipschitz bound.}\enspace
For \(a,a'\in B_A\), test the minimum at \(a'\) with the start \(z_1\) chosen for \(a\). The Lipschitz estimate in the proof of Lemma~\ref{start-localization} and \eqref{bounds} give
\[
 \begin{aligned}
 W^\e(a')-W^\e(a)
 &\le G(x+\e a',z_1,\e)-G(x+\e a,z_1,\e)\\
 &\quad+R(x+\e a',z_1,\e)-R(x+\e a,z_1,\e)\le C_A|a'-a|.
 \end{aligned}
\]
Interchanging \(a,a'\) bounds the absolute difference.

\smallskip\noindent\textup{\bfseries (iii) Relative compactness.}\enspace
Arzelà--Ascoli on successive closed balls and a diagonal extraction give locally uniform convergence along a subsequence.
\end{proof}

\section{General theory for Lipschitz initial data}\label{lipsection}

\subsection{Proof of Theorem~\ref*{waveforms}\textup{(i)}}\label{lip-waveform-proof}

Let \(\e_j\to0^+\) with \(\theta_{\e_j}\to\theta\). By Proposition~\ref{waveform-compactness} in Section~\ref{waveform-compactness-section}, \(W^{\e_j}\) has a locally uniformly convergent subsequence. Fix any such subsequence, still indexed by \(j\), and denote its limit by \(W\). Recall that \((z,G_*,R_*)\in\mathcal D\) if and only if there are starts \(z_j\in\R^n\) on a further subsequence such that
\[
 z_j\to z,\qquad
 G(x+\e_j a,z_j,\e_j)+\bar U^{\e_j}(a,0)\to G_*(a),\qquad
 R(x+\e_j a,z_j,\e_j)\to R_*(a),
\]
with both function limits finite and locally uniform in \(a\).

\begin{lemma}[Joint limits of the costs]\label{joint-cost-lemma}
The first coordinates of \(\mathcal D\) form \(M\). Write \(q_z=(x-z)/t\) and \(E(q)=h(p)\) for \(p\in\partial\beta(q)\).
    
\smallskip\noindent\textup{\bfseries (i) Limits of individual costs.}\enspace
For each \((z,G_*,R_*)\in\mathcal D\), \(G_*\) is convex, \(G_*(0)\ge0\), and
\begin{equation}\label{fixed-cost-equation}
 \partial G_*(a)\subseteq\partial\beta(q_z),\qquad
 H(\theta+a,D_a(G_*+R_*))=E(q_z).
\end{equation}
The equation holds in the viscosity sense. The quantities \(\Lip G_*\), \(\Lip R_*\) and \(\|R_*\|_\infty\) are bounded uniformly over the triples.

\smallskip\noindent\textup{\bfseries (ii) Minimization over starting points.}\enspace
For each \((a,s)\),
\begin{equation}\label{spacetime}
 \begin{aligned}
 \liminf_j U^{\e_j}(a,s)
   &=\min_{(z,G_*,R_*)\in\mathcal D}\{G_*(a)+R_*(a)-sE(q_z)\},\\
 \liminf_j\bar U^{\e_j}(a,s)
   &=\min_{(z,G_*,R_*)\in\mathcal D}\{G_*(a)-sE(q_z)\}.
 \end{aligned}
\end{equation}
The two centered value functions are locally equicontinuous in \((a,s)\).
\end{lemma}

\begin{proof}
\emph{Time increments at fixed endpoints.}
Put \(f(r)=r\beta(q/r)\). By \eqref{action-defect}, \(k^{-1}A_{kr}(0,kq)\to f(r)\).
Apply \eqref{duration-curvature} at duration \(k\) with increment \(k\sigma\), divide by \(k\) and let \(k\to\infty\). For \(|q|\le D\) and \(|\sigma|\le1/2\),
\[
 0\le f(1+\sigma)+f(1-\sigma)-2f(1)\le C_D\sigma^2 .
\]
For \(p\in\partial\beta(q)\), \(f(r)\ge p\cdot q-rh(p)\), with equality at \(r=1\). Both errors above this supporting line are nonnegative. Hence
\[
 0\le f(1+\sigma)-f(1)+\sigma h(p)\le C_D\sigma^2 .
\]
Thus \(E(q)=-f'(1)\) is a uniform limit of continuous difference quotients on bounded sets.
Taking \(q=(X-Y)/\tau\) and \(\sigma=(\tau'-\tau)/\tau\) in this estimate and using \eqref{scale-match}, we obtain
\begin{equation}\label{time}
 A_{\tau'}(Y,X)-A_\tau(Y,X)
 =\tau'\beta\big((X-Y)/\tau'\big)-\tau\beta(q)+o(1)
 =-(\tau'-\tau)E(q)+o(1)
\end{equation}
as \(\tau\to\infty\), uniformly for bounded \(q\) and \(\tau'-\tau\).

\smallskip\noindent\emph{Limits along a prescribed sequence of starts.}
In the definition of \(\mathcal D\), adding the effective increment cancels \(u(x+\e_j a,t)\), giving
\[
 G(x+\e_j a,z_j,\e_j)+\bar U^{\e_j}(a,0)
 =G(x,z_j,\e_j)+\frac{t}{\e_j}
   \big[\beta(q_{z_j}+\e_j a/t)-\beta(q_{z_j})\big].
\]
At \(a=0\), we have \(G(x,z_j,\e_j)\to G_*(0)\ge0\), so
\[
 g(z)+t\beta(q_z)-u(x,t)=\lim_j\e_j G(x,z_j,\e_j)=0.
\]
Conversely, if \(z_j=z\in M\), the first term on the right vanishes.
Local Lipschitz continuity of \(\beta\) and \eqref{bounds} give compactness on each ball, hence a triple over \(z\).
The bounds on \(\Lip G_*,\Lip R_*\) and \(\|R_*\|_\infty\) are uniform since \(M\) is compact.

The displayed objective is convex in \(a\). For \(p_j\in\partial\beta(q_{z_j}+\e_j(a+b)/t)\), convexity and the closed graph of \(\partial\beta\) give
\[
 G_*(a+b)-G_*(a)\le\limsup_j p_j\cdot b
                \le\max_{p\in\partial\beta(q_z)}p\cdot b .
\]
This proves the subgradient inclusion in \eqref{fixed-cost-equation}. For the same starts, \eqref{time} gives the two objective limits
\[
 \begin{aligned}
 \frac{g(z_j)-u(x,t)}{\e_j}
   +\left(\frac{t}{\e_j}+s\right)
      \beta\!\left(\frac{x+\e_j a-z_j}{t+\e_j s}\right)
   &\longrightarrow G_*(a)-sE(q_z),\\
 \frac{g(z_j)-u(x,t)}{\e_j}
   +A_{t/\e_j+s}(z_j/\e_j,x/\e_j+a)
   &\longrightarrow G_*(a)+R_*(a)-sE(q_z).
 \end{aligned}
\]
Both limits are locally uniform in \((a,s)\). The microscopic objective in the second line solves
\(\partial_s V+H(\theta_{\e_j}+a,D_aV)=0\). Viscosity stability gives the equation in \eqref{fixed-cost-equation}.

\smallskip\noindent\emph{Passage to the minima.}
Fix \((a,s)\) and write \(F_j(z)\) for either objective at start \(z\). Every triple is realized on some subsequence \(j_k\), so
\[
 \liminf_j\min_z F_j(z)\le\lim_k F_{j_k}(z_{j_k}).
\]
For the reverse inequality choose \(j_k\) realizing the left side and \(z_{j_k}\) minimizing \(F_{j_k}\). The coercive comparison of Lemma~\ref{start-localization} at time \(t+\e_j s\) bounds the starts. For \(|a|+|s|\le A\), \eqref{bounds} and \eqref{time} give
\[
 |F_j(z)-G(x,z,\e_j)|\le C_A
\]
on a ball containing these starts and \(M\). Testing at any \(z_0\in M\) now gives
\[
 0\le G(x,z_{j_k},\e_{j_k})
    \le F_{j_k}(z_{j_k})+C_A
    \le F_{j_k}(z_0)+C_A\le 2C_A .
\]
After extraction the minimizing starts therefore realize a triple, with equality in the first inequality. Applying this argument to each objective proves \eqref{spacetime}. On the same ball, Lemma~\ref{action-variation} and local Lipschitz continuity of \(\beta\) bound the change in either objective by \(C_A(|a-a'|+|s-s'|)\). Taking minima preserves this bound.
\end{proof}

\begin{proof}[Proof of Theorem~\ref{waveforms}\textup{(i)}]
\emph{Representation of the waveform.}
For each \(\e>0\), \(U^\e(a,0)=W^\e(a)+\bar U^\e(a,0)\). Along the chosen subsequence \(W^{\e_j}\to W\) locally uniformly. Since \(|\bar U^{\e_j}(a,0)|\le\Lip(g)|a|\), taking lower limits at fixed \(a\) gives
\[
 W(a)=\liminf_j U^{\e_j}(a,0)-\liminf_j\bar U^{\e_j}(a,0).
\]
Inserting the two minima from \eqref{spacetime} gives \eqref{liplimit}.

\smallskip\noindent\emph{Spatial differentiability.}
Suppose \(p=D_xu(x,t)\) exists. Testing each \(z\in M\) at \(x+rd\) in \eqref{values} gives
\[
 p\cdot d\le\lim_{r\downarrow0}\frac{t}{r}\,[\beta(q_z+rd/t)-\beta(q_z)]
            =\max_{p'\in\partial\beta(q_z)}p'\cdot d \qquad(d\in\R^n).
\]
Thus \(p\in\partial\beta(q_z)\) and \(E(q_z)=h(p)\) for every \(z\in M\).
On \emph{any} further subsequence, the time term in \eqref{spacetime} is independent of the triple. Hence
\[
 \liminf_j U^{\e_j}(a,s)=\lim_j U^{\e_j}(a,0)-sh(p)
                       =p\cdot a+W(a)-sh(p)
\]
and the same identity holds for \(\bar U^{\e_j}\) with \(W\) omitted. The lower limits are unchanged by further extraction, so equicontinuity gives
\begin{equation}\label{differentiable-tangent}
 U^{\e_j}(a,s)\to p\cdot a+W(a)-sh(p),\qquad
 \bar U^{\e_j}(a,s)\to p\cdot a-sh(p)
\end{equation}
locally uniformly. In the first limit, stability for the evolutionary equation gives \(H(\theta+a,p+DW)=h(p)\). Thus \(W(\cdot-\theta)\in S_p\). In the second limit, taking \(a=0\), \(s=\pm1\) gives \(u_t(x,t)=-h(p)\), since every sequence of scales admits such an extraction.
\end{proof}

\subsection{Phase and duration estimates}

By \eqref{costs}, the endpoint trace has the cost formula
\begin{equation}\label{coupled-waveforms}
 b^\e(x,\eta)=\min_z\{G(x,z,\e)+R(\e\eta,z-x+\e\eta,\e)\}.
\end{equation}
The terminal phase enters only through the running cost. Here and below the arguments of \(R\) use a common lift of \(\eta\).

\begin{lemma}[Endpoint, phase and duration estimates]\label{phase-waveform-estimates}
There is a constant \(C=C(H,\Lip g)\) with the following properties.

\smallskip\noindent\textup{\bfseries (i) Endpoint and phase.}\enspace For \(0<\e\le t\), \(|b^\e(x,\eta)|\le C\), and
\begin{equation}\label{common-equicont}
 |b^\e(x',\eta')-b^\e(x,\eta)|
 \le 2\Lip(g)\frac{|x'-x|}{\e}+C\dist_{\T^n}(\eta',\eta).
\end{equation}

\smallskip\noindent\textup{\bfseries (ii) Duration.}\enspace If \(t/\e,t/\e'\ge2\) and \(|t/\e'-t/\e|\le1\), then
\begin{equation}\label{duration-lip}
 |b^{\e'}(x,\eta)-b^\e(x,\eta)|\le C|t/\e'-t/\e| .
\end{equation}
\end{lemma}

\begin{proof}
\textup{(i)} Let \(z_0\) minimize the effective cost and \(z_1\) the trace in \eqref{coupled-waveforms}. The constant path and superlinearity give \(|x-z_i|\le Ct\). By \eqref{bounds},
\[
 G(x,z_1,\e)-C\le b^\e(x,\eta)\le G(x,z_0,\e)+C=C .
\]
This bounds both \(|b^\e|\) and \(G(x,z_1,\e)\). For a trace minimizer at \(x+\e a\), the translation estimate in Lemma~\ref{start-localization} gives \(G(x,z_1,\e)\le C_A\) when \(|a|\le A\).

At fixed phase the starts \(z\) and \(z+x'-x\) give identical microscopic endpoints. At fixed \(x\), changing phase translates both endpoints by the same vector. Applying Lemma~\ref{action-variation} and comparing in both directions in \eqref{endpoint-function} gives
\[
 \begin{aligned}
 \e|b^\e(x',\eta)-b^\e(x,\eta)|
   &\le\sup_z |g(z+x'-x)-g(z)|+|u(x',t)-u(x,t)|
     \le2\Lip(g)|x'-x|,\\
 |b^\e(x,\eta')-b^\e(x,\eta)|
   &\le C\dist_{\T^n}(\eta',\eta).
 \end{aligned}
\]

\smallskip\noindent\textup{(ii)} Match \(z\) to \(z'=x+(\e'/\e)(z-x)\), keeping both microscopic endpoints fixed. Put \(\tau=t/\e\) and \(\tau'=t/\e'\). At a minimizing start for either scale, \(|x-z|+|g(z)-u(x,t)|\le Ct\), and
\[
 \frac{z'-z}{\e'}=(\tau'-\tau)\frac{x-z}{t},\qquad
 \frac{g(z')-u(x,t)}{\e'}-\frac{g(z)-u(x,t)}{\e}
 =\frac{g(z')-g(z)}{\e'}+\frac{\tau'-\tau}{t}(g(z)-u(x,t)).
\]
Thus the initial term changes by at most \(C|\tau'-\tau|\). The action has the same bound by \eqref{action-rescale} in both directions and the energy bound of Lemma~\ref{path-estimates}. Comparison at the matched starts proves \eqref{duration-lip}.
\end{proof}

\subsection{Proof of Theorem~\ref*{choice}\textup{(i)}}

\noindent\textbf{Compactness at a prescribed phase.}\enspace
If \(\theta\) is attainable, Proposition~\ref{waveform-compactness} gives \(\mathcal W_\theta\ne\varnothing\). The same bounds give relative compactness of \(\mathcal W_\theta\). To see that it is closed, let \(W_j\in\mathcal W_\theta\) with \(W_j\to W\) locally uniformly. Choose \(0<\e_j<1/j\) from a sequence realizing \(W_j\) so that
\[
 \dist_{\T^n}(\theta_{\e_j},\theta)+\|W^{\e_j}-W_j\|_j<1/j.
\]
These scales realize \(W\) at \(\theta\).

\smallskip\noindent\textbf{Sampling the duration.}\enspace
Choose a sequence \(\e_j\) realizing \(W\in\mathcal W_\theta\), and put \(N_j=\lfloor t/\e_j\rfloor\). After extraction, \(t/\e_j-N_j\to s\in[0,1]\). For \(\e'_j=t/(N_j+s)\), the two microscopic durations differ by \(o(1)\). In particular
\[
 \dist_{\T^n}(\theta_{\e'_j},\theta_{\e_j})
 \le \frac{|x|}{t}\big|t/\e'_j-t/\e_j\big| .
\]
Compare the endpoints and phases at scale \(\e'_j\) by \eqref{common-equicont}, then change the scale by \eqref{duration-lip}. From \eqref{endpoint-function},
\[
 \begin{aligned}
 \|W^{\e'_j}-W^{\e_j}\|_A
 &\le 2A\Lip(g)\frac{|\e'_j-\e_j|}{\e'_j}
    +C\dist_{\T^n}(\theta_{\e'_j},\theta_{\e_j})+C|t/\e'_j-t/\e_j|\\
 &\le C_{A,x,t}|t/\e'_j-t/\e_j|\longrightarrow0 .
 \end{aligned}
\]
Thus the samples at \(N_j+s\) have limit \(W\) and phase limit \(\theta\). Conversely, every sequence in \eqref{all-lip-test} realizes its limit at \(\theta\) by definition. Example~\ref{eg-startheight} realizes each finite cardinality \(m\ge2\) at one phase, and Example~\ref{eg-terminal} realizes a singleton.

\subsection{Local dependence on the initial data}

For a Lipschitz datum \(g\), the effective gap at the fixed target \((x,t)\) is
\[
 \Delta_g(z)=g(z)+t\beta(q_z)-u_g(x,t)=\e G(x,z,\e).
\]
Adding a constant to \(g\) leaves both \(\Delta_g\) and \(W_g^\e\) unchanged.

\begin{proposition}[Stability of the waveforms]\label{datum-stability}
Let \(g,\widetilde g\) be Lipschitz with the same set \(M\) of effective minimizing starts. Normalize them so that \(u_{\widetilde g}(x,t)=u_g(x,t)\). If
\[
 \widetilde g(z)-g(z)=o(\Delta_g(z))
 \qquad\text{as }\dist(z,M)\to0,\quad z\notin M,
\]
then for every \(A>0\),
\[
 \|W^\e_{\widetilde g}-W^\e_g\|_A\longrightarrow0
 \qquad(\e\to0^+).
\]
In particular, \(\mathcal W_\theta(\widetilde g)=\mathcal W_\theta(g)\) for every attainable phase \(\theta\).
\end{proposition}

\begin{proof}
By Lemma~\ref{start-localization}, the effective and microscopic minimizing starts at \(x+\e a\) approach \(M\) uniformly for \(|a|\le A\). At each start the gap for its datum is \(O_A(\e)\). The normalization and the hypothesis give
\[
 \Delta_{\widetilde g}(z)=\Delta_g(z)+\widetilde g(z)-g(z)
                         =(1+o(1))\Delta_g(z)\qquad(z\to M).
\]
For a common \(C_A\), all four minima may thus be taken over \(E_\e=\{z:\Delta_g(z)\le C_A\e\}\), which shrinks to \(M\) by coercivity. In \eqref{values} each increment lies between the minimum and maximum of \(\widetilde g-g\) on \(E_\e\). Subtracting the two increments gives
\[
 \|W^\e_{\widetilde g}-W^\e_g\|_A
 \le\frac{1}{\e}\osc_{E_\e}(\widetilde g-g)
 \le\frac{2}{\e}\sup_{E_\e}|\widetilde g-g|=o(1). \qedhere
\]
\end{proof}

The conclusion can fail for an \(O(\Delta_g)\) perturbation. In Example~\ref{eg-slope}, \(g(z)=|z|\lambda(|z|)\) and \(\Delta_g(z)\asymp|z|\) near zero. Taking \(\widetilde g(z)=|z|\) preserves \(M=\{0\}\) and the effective value. The calculation there gives one limiting height for \(\widetilde g\) and a nontrivial interval of heights for \(g\).

\begin{corollary}[Local expansions at isolated minimizing starts]\label{local-expansions}
Let \(M=\{z_1,\ldots,z_l\}\). At each \(z_i\) assume \textup{(i)} or \textup{(ii)} below for some \(c>0\). Fix \(A>0\). For small \(\e\) and \(|a|\le A\), both minima in \eqref{values} at \(x+\e a\) may be restricted to the starts below with \(|b|\le C_A\). Omitting the remainders changes \(W_g^\e\) by \(o(1)\) uniformly on \(B_A\).

\smallskip\noindent\textup{\bfseries (i) Linear growth.}\enspace
If \(\Delta_g(z_i+d)\ge c|d|\) for small \(d\) and \(g(z_i+d)=g(z_i)+g_i(d)+o(|d|)\) with \(g_i\) positively homogeneous, then
\[
 z=z_i+\e b,\qquad g(z)=g(z_i)+\e g_i(b)+o_A(\e).
\]

\smallskip\noindent\textup{\bfseries (ii) Quadratic lower bound.}\enspace
If \(\Delta_g(z_i+d)\ge c|d|^2\) for small \(d\) and \(g\) admits a second-order Taylor expansion at \(z_i\), then
\[
 z=z_i+\sqrt\e\, b,\qquad
 g(z)=g(z_i)+\sqrt\e\,Dg(z_i)\cdot b+\tfrac{\e}{2}b^\top D^2g(z_i)b+o_A(\e).
\]
\end{corollary}

\begin{proof}
By \eqref{localize}, \(\Delta_g(z)\le C_A\e\) at each minimizing start. The two lower bounds give \(|z-z_i|\le C_A\e\) and \(|z-z_i|\le C_A\sqrt\e\), respectively, after enlarging \(C_A\). On each ball the remainder is \(o(\e)\) uniformly. Apply the comparison in the proof of Proposition~\ref{datum-stability} on their union.
\end{proof}

When Corollary~\ref{local-expansions}\textup{(i)} applies at every start, \(g(z_i)+t\beta(q_{z_i})=u_g(x,t)\) gives
\[
 \begin{aligned}
 W_g^\e(a)
 &=\min_{i,\,|b|\le C_A}
   \{g_i(b)+A_{t/\e}(z_i/\e+b,x/\e+a)-(t/\e)\beta(q_{z_i})\}\\
 &\quad-\min_{i,\,|b|\le C_A}
   \{g_i(b)+\max_{p\in\partial\beta(q_{z_i})}p\cdot(a-b)\}+o_A(1).
 \end{aligned}
\]
In the second minimum, the convex difference quotients of \(\beta\) converge to its directional derivative uniformly for bounded \(a-b\).

\subsection{Proof of Theorem~\ref*{cell-distance}\textup{(i)}}

To include the uniformity in \eqref{phase-uniform}, take \(\e_j\to0^+\) and attainable phases \(\eta_j\) with \(\dist_{\T^n}(\eta_j,\theta_{\e_j})\to0\). From any subsequence, extract a common phase limit \(\theta\) and, by Proposition~\ref{waveform-compactness}, a locally uniform limit of the waveforms. By Lemma~\ref{joint-cost-lemma} we may then take \(U^{\e_j}(\cdot,0)\to U\) locally uniformly, with
\[
 U(a)=\min_{(z,G_*,R_*)\in\mathcal D}\{G_*(a)+R_*(a)\}.
\]

\smallskip\noindent\textbf{A cell solution for one triple.}\enspace
For each triple we need a momentum \(p\) with \(G_*(a)\ge p\cdot a\) for all \(a\). The choice depends on spatial differentiability.
\[
 \begin{array}{lll}
 \text{at a shock,}& p\in\partial G_*(0),&
       G_*(a)\ge G_*(0)+p\cdot a\ge p\cdot a,\\
 \text{at a differentiability point,}&p=D_xu(x,t),&
       G_*(a)\ge\min_{\mathcal D}G_*(a)=p\cdot a .
 \end{array}
\]
In both cases \(p\in\partial\beta(q_z)\) by \eqref{fixed-cost-equation} and the proof of Theorem~\ref{waveforms}\textup{(i)}. Thus \(h(p)=E(q_z)\).

Choose a periodic corrector \(\chi\in C_p\) and a constant \(c\) so large that \(p\cdot a+\chi(\theta+a)+c\ge G_*(a)+R_*(a)\) on \(\overline B_A\). Define \(v\) on \(\R^n\) by
\[
 v(\theta+a)=\min\{G_*(a)+R_*(a)-p\cdot a,\ \chi(\theta+a)+c\}.
\]
To check the equation, denote the two entries of this minimum by \(f_1,f_2\), as functions of \(y=\theta+a\). Both solve \(H(y,p+Df_i)=h(p)\) by \eqref{fixed-cost-equation}. The action formula for their stationary evolutions gives, for \(s>0\),
\[
 \begin{aligned}
 \min_i f_i(y)
 &=\min_i\inf_{\xi\in\R^n}
   \{f_i(\xi)+A_s(\xi,y)-p\cdot(y-\xi)+sh(p)\}\\
 &=\inf_{\xi\in\R^n}
   \{\min_i f_i(\xi)+A_s(\xi,y)-p\cdot(y-\xi)+sh(p)\}.
 \end{aligned}
\]
Thus their minimum is stationary as well. Here
\[
 \min\{-\|R_*\|_\infty,\min\chi+c\}\le v\le\max\chi+c,\qquad
 p\cdot a+v(\theta+a)=G_*(a)+R_*(a)\quad (|a|\le A).
\]
In particular \(v\in S_p\).

\smallskip\noindent\textbf{A finite minimum on the observation ball.}\enspace
At each point \(a_i\) of a finite \(\sigma\)-net of \(\overline B_A\), take a triple attaining \(U(a_i)\) and the corresponding \(p_i,v_i\). For \(|a-a_i|\le\sigma\) in the ball, Lemma~\ref{joint-cost-lemma} gives
\[
 \begin{aligned}
 0&\le\min_l\{p_l\cdot a+v_l(\theta+a)\}-U(a)\\
  &\le p_i\cdot(a-a_i)+v_i(\theta+a)-v_i(\theta+a_i)+U(a_i)-U(a)
    \le C\sigma .
 \end{aligned}
\]
Choose lifts \(\eta_j\to\theta\). Then
\[
 \begin{aligned}
 &\sup_{|a|\le A}\left|U^{\e_j}(a,0)-\min_i\{p_i\cdot a+v_i(\eta_j+a)\}\right|\\
 &\qquad\le\|U^{\e_j}(\cdot,0)-U\|_A+C\sigma+\max_i\Lip(v_i)|\eta_j-\theta| .
 \end{aligned}
\]
First choose \(\sigma\) and then \(j\) to obtain \eqref{shock-comparison}. At a differentiability point all \(p_i=p\), so \(\min_i v_i\in S_p\). Subtracting \(\bar U^{\e_j}(\cdot,0)\to p\cdot a\) gives \eqref{distance-cell}. Every subsequence admits this construction, which proves the uniformity in \eqref{phase-uniform}.

\subsection{Proof of Theorem~\ref*{cell-error}}

Let \(p=D_xu(x,t)\). We first bound the energy of every minimizing path by two time differences. We then transfer this bound from \(U^\e\) to \(W^\e\) in the spatial viscosity inequalities.

\smallskip\noindent\textbf{(i) Finite-scale bound.}\enspace
At time \(\tau>0\), the constant path and superlinearity bound \(|x+\e a-z|/\tau\) for both minimizing starts. For \(\tau\ge\e\) test each minimum at the other's start. For \(\tau<\e\) compare both values with the datum. This gives
\[
 |u^\e(x+\e a,\tau)-u(x+\e a,\tau)|
 \le\begin{cases}
 C\e,&\tau\ge\e\quad\text{by \eqref{bounds}},\\
 C\tau,&0<\tau<\e .
 \end{cases}
\]
Since \(\Lip u(\cdot,\tau)\le\Lip g\), the error relative to \(u(x,\tau)\) is at most \(C(1+A)\e\) on \(B_A\).

Let \(\gamma\) be a minimizing path at \((x+\e a,t)\) in microscopic time. Keeping its start fixed in \eqref{action-rescale} gives
\[
 u^\e(x+\e a,t\pm r)\le u^\e(x+\e a,t)\mp r e(\gamma)+Cr^2/t
 \qquad (0<r<t/2).
\]
The backward difference bounds \(e(\gamma)\) from below and the forward difference from above. Substituting the effective values gives
\[
 \frac{u(x,t-r)-u(x,t)}{r}-C\left(\frac rt+\frac{(1+A)\e}r\right)
 \le e(\gamma)\le
 \frac{u(x,t)-u(x,t+r)}{r}+C\left(\frac rt+\frac{(1+A)\e}r\right).
\]
Both quotients differ from \(h(p)\) by at most \(\omega_t(r)\). Hence
\[
 |e(\gamma)-h(p)|\le\omega_t(r)+C\left(\frac rt+\frac{(1+A)\e}{r}\right).
\]

\emph{Spatial tests for \(U^\e\).}
Put \(\tau=t/\e\). Varying the last endpoint by \(d\) along \(\gamma(s)+(s/\tau)d\) gives, by first variation,
\[
 U^\e(a+d,0)-U^\e(a,0)\le P_\gamma\cdot d+O_\tau(|d|^2),
 \quad P_\gamma=L_q(\gamma(\tau),\dot\gamma(\tau)),\quad
 H(\theta_\e+a,P_\gamma)=e(\gamma).
\]
For fixed \(\tau\), Lemma~\ref{path-estimates} bounds the remainder locally uniformly in \(a\) for all minimizing paths. Adding the estimates for \(d\) and \(-d\) gives
\[
 U^\e(a+d,0)+U^\e(a-d,0)-2U^\e(a,0)\le C_\tau |d|^2 .
\]
Thus \(U^\e(\cdot,0)\) is locally semiconcave. If \(\varphi\) touches from below at \(a\), the first variation bound forces \(D\varphi(a)=P_\gamma\), so the lower energy bound applies.

If \(\varphi\) touches from above, take \(d=H_p(\theta_\e+a,D\varphi(a))\) and let \(P_\lambda\) be a terminal momentum at \(a-\lambda d\). Applying the first variation bound there with increment \(\lambda d\) gives
\[
 D\varphi(a)\cdot d+o(1)
 \le\frac{U^\e(a,0)-U^\e(a-\lambda d,0)}{\lambda}
 \le P_\lambda\cdot d+C_\tau\lambda|d|^2\qquad(\lambda\downarrow0).
\]
Since \(H\) is convex in momentum and \(P_\lambda\) is bounded,
\[
 \begin{aligned}
 H(\theta_\e+a,D\varphi(a))
 &\le H(\theta_\e+a,P_\lambda)+d\cdot(D\varphi(a)-P_\lambda)\\
 &\le H(\theta_\e+a-\lambda d,P_\lambda)+o(1).
 \end{aligned}
\]
Applying the upper energy bound at \(a-\lambda d\) and letting \(\lambda\downarrow0\) gives
\[
 H(\theta_\e+a,D\varphi(a))\le h(p)+\omega_t(r)+C\left(\frac rt+\frac{(1+A)\e}r\right).
\]

\emph{Spatial tests for \(W^\e\).}
On any ball compactly contained in \(B_A\), mollify \(\bar U^\e(\cdot,0)-p\cdot a\) to \(\psi_\nu\). Then
\[
 \|D\psi_\nu\|_\infty\le\omega_x(A\e),\qquad
 U^\e(a,0)-p\cdot a-\psi_\nu(a)\longrightarrow W^\e(a)
\]
locally uniformly. A test \(\varphi\) for the left side lifts to the test \(\varphi+p\cdot a+\psi_\nu\) for \(U^\e\), with the same direction of contact. The momentum bounds above and \(\Lip u(\cdot,t)\le\Lip g\) give
\[
 |H(\theta_\e+a,p+D\varphi+D\psi_\nu)-H(\theta_\e+a,p+D\varphi)|
 \le C|D\psi_\nu|\le C\omega_x(A\e).
\]
Passing to the limit in both viscosity inequalities gives
\begin{equation}\label{res-free-increment}
 \operatorname{Res}_{\e,A}(W^\e)\le C\omega_x(A\e)+\omega_t(r)
          +C\left(\frac rt+\frac{(1+A)\e}{r}\right)
 \qquad(0<r<t/2).
\end{equation}
When \(4(1+A)\e<t\), take \(r=\sqrt{t(1+A)\e}\). Otherwise the momentum bounds give \(\operatorname{Res}_{\e,A}(W^\e)\le C\le2C\sqrt{(1+A)\e/t}\). This proves \eqref{res-tangent}.

\smallskip\noindent\textbf{(ii) Vanishing time error.}\enspace
By \eqref{differentiable-tangent}, \(u_t(x,t)=-h(p)\), so \(\omega_t(r)\to0\). Taking the upper limit in \eqref{res-tangent} gives part~\textup{(ii)}.

\smallskip\noindent\textbf{(iii) Power rates.}\enspace
Under the stated Hölder assumptions \(\omega_x(r)=O(r^\gamma)\), and
\[
 \left|u(x,t+s)-u(x,t)+s h(p)\right|
 =\left|\int_0^s[u_t(x,t+\sigma)-u_t(x,t)]\dd\sigma\right|
 =O(|s|^{1+\alpha}).
\]
Thus \(\omega_t(r)=O(r^\alpha)\). At \(r=\e^{1/(1+\alpha)}\), \eqref{res-free-increment} gives
\[
 \operatorname{Res}_{\e,A}(W^\e)
 \le C_{A,t}\big(\e^\gamma+\e^{\alpha/(1+\alpha)}
                             +\e^{1/(1+\alpha)}\big)
 =O\!\left(\e^{\min\{\gamma,\alpha/(1+\alpha)\}}\right)
\]
since \(0<\alpha\le1\). This proves \eqref{res-wave}. Joint \(C^2\) regularity gives \(\alpha=\gamma=1\).

\section{\texorpdfstring{\(C^1\)}{C¹} or locally semiconcave initial data}\label{smoothsection}

Throughout this section \(g\) is \(C^1\) or locally semiconcave near \(M\).

\subsection{Proof of Theorem~\ref*{waveforms}\textup{(ii)}}

\begin{lemma}[Supporting momenta and the effective tangent]\label{supporting-momenta}
\textup{\bfseries (i) Supporting momenta.}\enspace Near \(M\), uniformly for \(p\in D^+g(z)\) and small \(d\),
\begin{equation}\label{support}
 g(z+d)-g(z)\le p\cdot d+|d|\omega(|d|),\qquad\omega(r)\to0 .
\end{equation}
At each \(z\in M\), \(D^+g(z)\subseteq\partial\beta(q_z)\). In particular \(h(p)=E(q_z)\) for \(p\in D^+g(z)\).

\smallskip\noindent\textup{\bfseries (ii) Spatial tangent.}\enspace The centered effective values satisfy
\begin{equation}\label{effective-tangent}
 \bar U^\e(a,0)\longrightarrow\min_{p\in P}p\cdot a
 \qquad\text{locally uniformly in }a.
\end{equation}
Thus \(D_xu(x,t)=p\) exists exactly when \(P=\{p\}\).
\end{lemma}

\begin{proof}
For \(C^1\) data take the modulus of continuity of \(Dg\) on a compact neighborhood of \(M\). For locally semiconcave data a finite cover gives \(\omega(r)=Cr\). In both cases \(D^+g\) has closed graph and nonempty compact convex values in the ball of radius \(\Lip g\), so \(P\) is compact. At \(z\in M\), testing \(z-d\) in \eqref{values} and using \eqref{support} gives
\[
 t[\beta(q_z+d/t)-\beta(q_z)]\ge g(z)-g(z-d)
 \ge p\cdot d-|d|\omega(|d|).
\]
Taking directional derivatives gives \(p\in\partial\beta(q_z)\).

To keep the velocity fixed, translate both endpoints by \(\e a\). For \(z\in M\) and \(p\in D^+g(z)\), testing at \(z+\e a\) gives
\[
 \bar U^\e(a,0)\le\frac{g(z+\e a)-g(z)}{\e}
       \le p\cdot a+|a|\omega(\e|a|).
\]
Conversely let \(z_\e\) minimize at \(x+\e a\), and take \(p_\e\in D^+g(z_\e)\). Comparing with \(z_\e-\e a\) at \(x\) gives
\[
 \bar U^\e(a,0)=G(x,z_\e-\e a,\e)+\frac{g(z_\e)-g(z_\e-\e a)}{\e}
       \ge p_\e\cdot a-|a|\omega(\e|a|).
\]
By Lemma~\ref{start-localization} and the closed graph, every cluster point of \(p_\e\) belongs to \(P\), even along \(a_\e\to a\). This proves \eqref{effective-tangent} locally uniformly. The tangent is linear precisely when
\(\max_{p\in P}p\cdot a=\min_{p\in P}p\cdot a\) for all \(a\), that is, when \(P\) is a singleton.
\end{proof}

\begin{proof}[Proof of Theorem~\ref{waveforms}\textup{(ii)}]
Fix a subsequence with \(\theta_{\e_j}\to\theta\) and \(W^{\e_j}\to W\). We construct one periodic corrector for each \(p\in P\). We raise \(g\) to select starts supporting \(p\). At those starts the increase is only \(o(\e)\).

\smallskip\noindent\emph{Selection of a slope.}
For \(r\ge0\) put
\[
 g_{p,r}^\e(z)=\sup_{|b|\le r}\{g(z+\e b)-\e p\cdot b\}.
\]
The choice \(b=0\) gives \(g_{p,r}^\e\ge g\), while \eqref{support} gives
\[
 0\le g_{p,r}^\e(z)-g(z)\le\e r\omega(\e r)
       \qquad(z\in M,\ p\in D^+g(z)).
\]
Keep the original centering \(u(x,t)\) in the modified trace
\begin{equation}\label{branch}
 b_{p,r}^\e(\eta)=\min_z\left\{\frac{g_{p,r}^\e(z)-u(x,t)}{\e}
       +A_{t/\e}\!\left(\eta+\frac{z-x}{\e},\eta\right)\right\}.
\end{equation}
Testing at a start supporting \(p\) and using \eqref{bounds} gives
\[
 -C\le b^\e(x,\eta)=b_{p,0}^\e(\eta)\le b_{p,r}^\e(\eta)\le C+r\omega(\e r).
\]
For bounded \(r\), coercivity bounds the velocities at minimizing starts. Comparing the suprema in the datum and applying Lemma~\ref{action-variation} to the endpoints gives
\[
 |b_{p,r}^\e(\eta)-b_{p',r'}^\e(\eta')|
 \le(\Lip g+|p|)|r-r'|+r'|p-p'|+C\dist_{\T^n}(\eta,\eta').
\]
By Arzelà--Ascoli, pass to one subsequence on which the traces converge uniformly on \(P\times[0,R]\times\T^n\) for each finite \(R\). The limits increase with \(r\), lie in \([-C,C]\) and have a common Lipschitz bound in \(\eta\). For each \(p\), the outer limit in
\[
 v_p(\eta)=\lim_{r\to\infty}\lim_{j\to\infty} b_{p,r}^{\e_j}(\eta)
\]
is therefore uniform in \(\eta\).

\smallskip\noindent\emph{The spatial limit at slope \(p\).}
Choose integers \(r_j\uparrow\infty\) so slowly that \(\e_jr_j+r_j\omega(\e_jr_j)\to0\) and the error in the inner limit is at most \(1/r_j\) for all \(r\le2r_j\). Then \(b_{p,r_j\pm k}^{\e_j}\to v_p\) uniformly in \(\eta\) for each fixed integer \(k\). Write \(U_{p,j}\) for \(U^{\e_j}\) with datum \(g_{p,r_j}^{\e_j}\) and the original centering. The identity
\[
 g_{p,r_j}^{\e_j}(z+\e_j a)-\e_j p\cdot a
  =\sup_{|b-a|\le r_j}\{g(z+\e_j b)-\e_j p\cdot b\}
\]
places the right side between \(g_{p,r_j-k}^{\e_j}(z)\) and \(g_{p,r_j+k}^{\e_j}(z)\) for \(|a|\le k\) and \(r_j\ge k\). Minimizing in \(z\) gives
\[
 b_{p,r_j-k}^{\e_j}(\theta_{\e_j}+a)
 \le U_{p,j}(a,0)-p\cdot a
 \le b_{p,r_j+k}^{\e_j}(\theta_{\e_j}+a).
\]
Both bounds tend to \(v_p(\theta+a)\) locally uniformly.

\smallskip\noindent\emph{The time increment and the cell equation.}
For bounded \((a,s)\), let \(z_j\) minimize \(U_{p,j}(a,s)\). A start supporting \(p\) gives a uniform upper bound by \eqref{bounds} and \eqref{time}. Since \(g_{p,r_j}^{\e_j}\ge g\), coercivity bounds the starts. On this ball the objective with datum \(g\) differs from \(G(x,z_j,\e_j)\) by \(O(1)\), as in Lemma~\ref{joint-cost-lemma}. Thus
\[
 0\le G(x,z_j,\e_j)+
    \frac{g_{p,r_j}^{\e_j}(z_j)-g(z_j)}{\e_j}\le C .
\]
Both terms are nonnegative. The first implies that every limit \(z\) of \(z_j\) belongs to \(M\). For fixed \(b\), take \(p_j\in D^+g(z_j+\e_j b)\). By \eqref{support} and the second term, once \(|b|\le r_j\),
\[
 p_j\cdot b-|b|\omega(\e_j|b|)
 \le\frac{g(z_j+\e_j b)-g(z_j)}{\e_j}\le p\cdot b+C .
\]
Along \(z_j\to z\), use \(b=\rho d\) and the closed graph of \(D^+g\). Then
\[
 \min_{p'\in D^+g(z)}p'\cdot d\le p\cdot d+C/\rho
 \qquad(\rho>0,\ d\in\R^n).
\]
Letting \(\rho\to\infty\) and separating convex sets gives \(p\in D^+g(z)\). In particular \(E(q_z)=h(p)\) by Lemma~\ref{supporting-momenta}.

For minimizing starts \(z_j^s,z_j^0\) at times \(s,0\), respectively, set
\[
 \Delta_j(z)=A_{t/\e_j+s}(z/\e_j,x/\e_j+a)-A_{t/\e_j}(z/\e_j,x/\e_j+a).
\]
Testing each minimum at the other's start gives
\[
 \Delta_j(z_j^s)\le U_{p,j}(a,s)-U_{p,j}(a,0)\le\Delta_j(z_j^0).
\]
By \eqref{time}, both bounds equal \(-sh(p)+o(1)\) uniformly on compact sets, since the argument for the limiting starts also applies to converging \((a_j,s_j)\). Hence
\[
 U_{p,j}(a,s)\to p\cdot a+v_p(\theta+a)-sh(p).
\]
Viscosity stability gives \(H(\theta+a,p+Dv_p(\theta+a))=h(p)\), so \(v_p\in C_p\).

\smallskip\noindent\emph{Attainment of the lower envelope.}
We first prescribe an arbitrary terminal phase \(\eta\). Translating the start in \eqref{endpoint-function} gives
\[
 b^\e(x+\e a,\eta)+\bar U^\e(a,0)
 =\min_z\left\{\frac{g(z+\e a)-u(x,t)}{\e}
 +A_{t/\e}\!\left(\eta+\frac{z-x}{\e},\eta\right)\right\}.
\]
For \(r\ge|a|\), \(g(z+\e a)\le g_{p,r}^\e(z)+\e p\cdot a\). Taking \(j\to\infty\) and then \(r\to\infty\) yields, for each \(p\in P\),
\[
 \limsup_j\big[b^{\e_j}(x+\e_j a,\eta)+\bar U^{\e_j}(a,0)\big]
 \le p\cdot a+v_p(\eta).
\]

For the reverse bound, take a subsequence realizing the lower limit. Let \(z_j\) be the actual minimizing start at \(x+\e_j a\). By Lemma~\ref{phase-waveform-estimates} and its proof, \(G(x,z_j,\e_j)\le C_A\). After extraction,
\(z_j\to z\in M\) and \(p_j\in D^+g(z_j)\) converge to some \(p\in D^+g(z)\). For each fixed \(r\), \eqref{support} gives
\[
 \begin{aligned}
 \frac{g_{p,r}^{\e_j}(z_j-\e_j a)-g(z_j)}{\e_j}+p\cdot a
 &=\sup_{|b|\le r}
   \left\{\frac{g(z_j+\e_j(b-a))-g(z_j)}{\e_j}-p\cdot(b-a)\right\}\\
 &\le(r+|a|)\big(|p_j-p|+\omega(\e_j(r+|a|))\big)=o(1).
 \end{aligned}
\]
Testing \eqref{branch} at \(z_j-\e_j a\) keeps the action unchanged. Thus
\[
 p\cdot a+b_{p,r}^{\e_j}(\eta)
 \le b^{\e_j}(x+\e_j a,\eta)+\bar U^{\e_j}(a,0)+o(1).
\]
Let \(j\to\infty\) and then \(r\to\infty\). This \(p\) attains the lower envelope. By \eqref{effective-tangent} and the equicontinuity in \eqref{common-equicont},
\begin{equation}\label{phase-envelope}
 b^{\e_j}(x+\e_j a,\eta)\longrightarrow
 \min_{p\in P}\{p\cdot a+v_p(\eta)\}-\min_{p\in P}p\cdot a
\end{equation}
uniformly on \(\overline B_A\times\T^n\) for every \(A\). Taking \(\eta=\theta_{\e_j}+a\) proves \eqref{envelope} for the original limit \(W\).
\end{proof}

\subsection{Proof of Theorem~\ref*{choice}\textup{(ii)}}

For Lipschitz data, \eqref{duration-lip} bounds changes in the trace by the change of duration. Under the support estimate \eqref{support}, the action increment cancels the increment from the initial datum.

\begin{lemma}[Bounded changes of duration]\label{regular-duration}
For every \(A,S<\infty\),
\begin{equation}\label{slow}
 \sup_{\substack{|t/\e'-t/\e|\le S,\ \e'>0\\|a|\le A,\ \eta\in\T^n}}
 |b^{\e'}(x+\e'a,\eta)-b^\e(x+\e a,\eta)|\longrightarrow0
 \qquad(\e\to0^+).
\end{equation}
\end{lemma}

\begin{proof}
Match a start \(z\) at scale \(\e\) to \(z'=x+(\e'/\e)(z-x)\) at scale \(\e'\). With \(\sigma=t/\e'-t/\e\), we have
\[
 \frac{z'-x-\e'a}{\e'}=\frac{z-x-\e a}{\e},\qquad
 \frac{z'-z}{\e'}=\sigma q_z .
\]
Thus both microscopic endpoints agree. If either start minimizes, the proof of Lemma~\ref{phase-waveform-estimates} puts its limit points in \(M\). Since \(z'-z=O(\e)\), the other has the same limits.

Choose \(p_z\in D^+g(z)\) and \(p_{z'}\in D^+g(z')\). By \eqref{support},
\[
 \sigma p_{z'}\cdot q_z-o(1)
 \le\frac{g(z')-g(z)}{\e'}
 \le\sigma p_z\cdot q_z+o(1).
\]
Along \(z\to z_*\in M\), every limit \(p\) of either supergradient belongs to \(D^+g(z_*)\). By Lemma~\ref{supporting-momenta},
\[
 p\cdot q_{z_*}+\frac{g(z_*)-u(x,t)}{t}
 =p\cdot q_{z_*}-\beta(q_{z_*})=E(q_{z_*}).
\]
Adding \(\sigma(g(z)-u(x,t))/t\) to both bounds and using continuity of the energy gives, uniformly for \(|\sigma|\le S\),
\begin{equation}\label{costshift}
 \frac{g(z')-u(x,t)}{\e'}-\frac{g(z)-u(x,t)}{\e}
 =\frac{g(z')-g(z)}{\e'}+\frac{\sigma}{t}(g(z)-u(x,t))
 =\sigma E(q_z)+o(1).
\end{equation}
The common endpoints are \(Y=\eta+(z-x)/\e-a\) and \(X=\eta\), with \((X-Y)\e/t=q_z+\e a/t\). By \eqref{time} and \eqref{effective-tangent},
\[
 \begin{aligned}
 A_{t/\e'}(Y,X)-A_{t/\e}(Y,X)&=-\sigma E(q_z)+o(1),\\
 \bar U^{\e'}(a,0)-\bar U^\e(a,0)&=o(1).
 \end{aligned}
\]
The initial and action increments cancel when we test \eqref{endpoint-function} at the matched start. By \eqref{costshift},
\[
 b^{\e'}(x+\e'a,\eta)-b^\e(x+\e a,\eta)
 \le \sigma E(q_z)-\sigma E(q_z)+o(1)=o(1).
\]
Interchanging the scales proves \eqref{slow}.
\end{proof}

\begin{proof}[Proof of Theorem~\ref{choice}\textup{(ii)}]
\emph{Integer sampling.}
Suppose \(W^{\e_j}\to W\) and \(\theta_{\e_j}\to\theta\). Set \(N_j=\lfloor t/\e_j\rfloor\) and \(\e'_j=t/N_j\). First change the terminal phase from \(\theta_{\e_j}+a\) to \(\theta+a\) in \eqref{endpoint-function}, and then the duration from \(t/\e_j\) to \(N_j\). The phase bound \eqref{common-equicont} and Lemma~\ref{regular-duration} give
\[
 \sup_{|a|\le A}|W^{\e_j}(a)-b^{\e'_j}(x+\e'_j a,\theta+a)|
 \le C\dist_{\T^n}(\theta_{\e_j},\theta)+o_A(1)\to0 .
\]

Conversely, take integers \(N_j\to\infty\) realizing a limit in \eqref{integer-set}. We need physical scales with phase tending to \(\theta\), even if \([N_jx/t]\) stays away from \(\theta\). Set
\[
 \Gamma=\overline{\{[rx/t]:r\ge0\}} .
\]
To see that this compact semigroup is a group, take a convergent subsequence of \([Nx/t]\). Differences of widely separated indices give \(k_j\to\infty\) with \([k_jx/t]\to0\). Hence \([(k_j-r)x/t]\to[-rx/t]\) for each \(r>0\).

For each \(k\), some arc \(0\le s\le S_k\) covers \(\Gamma\) to within \(1/k\) by compactness. Since \(\theta-[N_jx/t]\in\Gamma\), we can choose \(s_{j,k}\in[0,S_k]\) so that
\[
 \dist_{\T^n}\big([(N_j+s_{j,k})x/t],\theta\big)<1/k .
\]
Put \(\e'_j=t/N_j\). For fixed \(k\), \eqref{slow} gives \(J_k\) such that whenever \(j\ge J_k\), \(\e=t/(N_j+s)\) and \(0\le s\le S_k\),
\[
 \sup_{|a|\le k,\,\eta\in\T^n}
 |b^\e(x+\e a,\eta)-b^{\e'_j}(x+\e'_j a,\eta)|<1/k .
\]
Choose the \(J_k\) strictly increasing. For \(J_k\le j<J_{k+1}\), put \(\e_j=t/(N_j+s_{j,k})\). By \eqref{common-equicont},
\[
 \dist_{\T^n}(\theta_{\e_j},\theta)<1/k,\qquad
 \sup_{|a|\le k}|W^{\e_j}(a)-b^{\e'_j}(x+\e'_j a,\theta+a)|\le(C+1)/k .
\]
Thus the physical scales realize the prescribed limit.

\smallskip\noindent\emph{Connectedness.}
Write \(F_N(a)=b^{t/N}(x+(t/N)a,\theta+a)\). Lemma~\ref{phase-waveform-estimates} gives relative compactness, and \eqref{slow} gives \(\|F_{N+1}-F_N\|_A\to0\) for every \(A\). Let \(d\) be a metric for locally uniform convergence. If the limit set were the union of disjoint nonempty compact sets \(K_1,K_2\), put \(\delta=d(K_1,K_2)/3>0\). For all large \(N\),
\[
 d(F_N,K_1\cup K_2)<\delta,\qquad d(F_N,F_{N+1})<\delta .
\]
The first inequality follows by compactness. The second prevents a step between the two \(\delta\)-neighborhoods, yet each must be visited infinitely often. This proves connectedness. For distinct \(W,V\in\mathcal W_\theta\), the image of \(\mathcal W_\theta\) under \(d(W,\cdot)\) contains \([0,d(W,V)]\). Restriction to \(\mathbb Q^n\) gives the matching upper bound on cardinality.

\smallskip\noindent\emph{Selection at a differentiability point.}
Suppose \(D_xu(x,t)=p\), so \(P=\{p\}\) by Lemma~\ref{supporting-momenta}.
From any sequence \(\e_j\to0^+\), extract a subsequence along which \(\theta_{\e_j}\) and \(W^{\e_j}\) converge. On a further subsequence, the linear terms in \eqref{phase-envelope} cancel, giving
\[
 b^{\e_j}(x+\e_j a,\eta)\longrightarrow v_p(\eta)
 \quad\text{uniformly on }\overline B_A\times\T^n,\qquad v_p\in C_p .
\]
Setting \(a=0\) shows that every uniform limit of \(b^\e(x,\cdot)\) belongs to \(C_p\), and along the full family
\begin{equation}\label{physical-trace}
 \sup_{\eta\in\T^n,\,|a|\le A}
 |b^\e(x+\e a,\eta)-b^\e(x,\eta)|\longrightarrow0 .
\end{equation}
For \(A\ge\sqrt n\), the translates \(\theta+a\), \(|a|\le A\), cover \(\T^n\). Hence for \(v\in C_p\),
\[
 \sup_{|a|\le A}|b^\e(x+\e a,\theta+a)-v(\theta+a)|
 =\|b^\e(x,\cdot)-v\|_{C(\T^n)}+o_A(1).
\]
Taking \(\e=t/N\) in this identity reduces \eqref{integer-set} to \eqref{integer-trace}.
\end{proof}

\subsection{Proof of Theorem~\ref*{cell-distance}\textup{(ii)}}

Let \(\e_j\to0^+\) and let \(\eta_j\) be attainable phases with \(\dist_{\T^n}(\theta_{\e_j},\eta_j)\to0\). By Proposition~\ref{waveform-compactness}, every subsequence admits a further subsequence on which
\[
 \theta_{\e_j},\eta_j\to\theta,\qquad W^{\e_j}\to W\in\mathcal W_\theta .
\]
Choose \(\delta_k=t/N_k\) realizing \(W\) in \eqref{integer-set}. For each \(j\), Lemma~\ref{phase-waveform-estimates} gives, along a subsequence in \(k\),
\[
 \begin{aligned}
 b^{\delta_k}(x+\delta_k a,\theta+a)&\longrightarrow W(a),\\
 b^{\delta_k}(x+\delta_k a,\eta_j+a)&\longrightarrow V_j(a),\qquad V_j\in\mathcal W_{\eta_j}.
 \end{aligned}
\]
Only the phase changes, so \eqref{common-equicont} gives
\[
 \inf_{V\in\mathcal W_{\eta_j}}\|W^{\e_j}-V\|_A
 \le\|W^{\e_j}-W\|_A+\|W-V_j\|_A
 \le\|W^{\e_j}-W\|_A+C\dist_{\T^n}(\theta,\eta_j)\to0 .
\]
This proves \eqref{phase-uniform} and, with \(\eta_j=\theta\), \eqref{distance-regular}. The descriptions of \(\mathcal W_\theta\) follow from Theorems~\ref{waveforms}\textup{(ii)} and~\ref{choice}\textup{(ii)}.

\section{Examples}

\subsection{Nonconvergent waveforms}\label{ex-nonconv}

\examplehead{Distinct normalized shapes after a half-period shift}\label{eg-terminal}
\examplemodel Let \(n=2\) and \((x,t)=((1,0),1)\). Put \(k(s)=\cos(2\pi s)\), \(B(s)=(1+k(s))/2\) and \(\varphi(y)=B(y_1)k(y_2)\). Take
\[
 H(y,p)=\tfrac12|p-D\varphi(y)|^2-\tfrac12|k'(y_2)|^2,\qquad
 g(z)=K|z_1-1|,\qquad K>\|B'\|_\infty.
\]
\exampleconclusion The effective solution is differentiable at the target, with \(D_xu(x,1)=0\). The phases \(0\) and \(\eta=(1/2,0)\) each give one limiting waveform,
\[
 \begin{aligned}
 \mathcal W_0&=\{W_0\},&
 W_0(a)&=(B(a_1)-1)k(a_2),\\
 \mathcal W_\eta&=\{W_\eta\},&
 W_\eta(a)&=B(1/2+a_1)k(a_2)+1-|k(a_2)|.
 \end{aligned}
\]
Both waveforms have height \(-1\). \(W_0\) is smooth, and \(W_\eta\) has corners at \(a_2=1/4\). Their difference after translation satisfies
\[
 \begin{aligned}
 W_\eta(a)-W_0(\eta+a)&=1+k(a_2)-|k(a_2)|,\\
 \inf_{c\in\R}\|W_\eta-W_0(\eta+\cdot)-c\|_\infty&=1 .
 \end{aligned}
\]
For \(C^1\) or locally semiconcave data near \(M\), \eqref{integer-trace} at a differentiability point gives \(\mathcal W_\eta=\{V(\eta-\theta+\cdot):V\in\mathcal W_\theta\}\) for all attainable \(\theta,\eta\).
\begin{exampleproof}
Integrating \(D\varphi\cdot\dot\gamma\) and minimizing in the horizontal coordinate gives
\[
 A_\tau(Y,X)=\varphi(X)-\varphi(Y)+\frac{(X_1-Y_1)^2}{2\tau}
 +\min_{\substack{\gamma(0)=Y_2\\\gamma(\tau)=X_2}}
    \frac12\int_0^\tau\big(\dot\gamma^2+|k'(\gamma)|^2\big)\dd r .
\]
Thus \(\beta(q)\ge|q|^2/2\), with equality for \(q_2=0\) by taking \(k'(Y_2)=0\) and \(\gamma\) constant. At \(x+\e a\), the microscopic cost from \((1+d,z_2)\) minus that from \((1,z_2)\) is at least
\[
 K|d|+\tfrac12(\e a_1-d)^2-\tfrac12(\e a_1)^2-\|B'\|_\infty|d|
 \ge (K-\|B'\|_\infty-\e|a_1|)|d|+\tfrac12d^2 .
\]
For small \(\e\) this forces \(z_1=1\) on \(B_A\). For the effective cost the quadratic lower bound on \(\beta\) is attained at \(z=(1,\e a_2)\), so \(u(x+\e a,1)=\e^2a_1^2/2\). In particular \(M=\{(1,0)\}\) and \(D_xu(x,1)=0\).

For periodic \(f\), define the vertical action on the circle by
\[
 \mathcal T_\tau f(y)=\min_{\gamma(\tau)=y}
 \left\{f(\gamma(0))+\tfrac12\int_0^\tau
   \big(|\dot\gamma|^2+|k'(\gamma)|^2\big)\dd r\right\}.
\]
The horizontal kinetic cost cancels the effective value. The remaining vertical action has initial datum \(-B(1/\e)k\).
The two wells \(k=\pm1\) give, uniformly for \(\tau\ge1,\ |b|\le1,\ y\in\T\),
\begin{equation}\label{two-well}
 \mathcal T_\tau[-bk](y)
  =\min_{\sigma=\pm1}\{1-\sigma(b+k(y))\}+O(\tau^{-1})
  =1-|b+k(y)|+O(\tau^{-1}).
\end{equation}
The monotone arc from the well \(k=\sigma\) to \(y\) has length at most \(1/2\). Traverse it at speed \(\sqrt{|k'|^2+\tau^{-2}}\) after waiting at the well. The travel time is at most \(\tau/2\). Per unit arc length the action density satisfies
\[
 \frac{|k'|^2+\tau^{-2}/2}{\sqrt{|k'|^2+\tau^{-2}}}\le |k'|+\tau^{-1}.
\]
The integral of \(|k'|\) on this arc is \(1-\sigma k(y)\). Including the initial cost \(-b\sigma\) gives the upper bound in \eqref{two-well}. Conversely, on a minimizing path,
\[
 4\pi^2\min_{0\le r\le\tau}\big(1-k(\gamma(r))^2\big)
 \le \frac1\tau\int_0^\tau |k'(\gamma)|^2\dd r\le C/\tau.
\]
At a time attaining this minimum, \(k_*=k(\gamma(r))=\sigma+O(\tau^{-1})\) for some \(\sigma=\pm1\). Since \((\dot\gamma^2+|k'|^2)/2\ge|(k\circ\gamma)'|\), splitting there gives the lower bound
\[
 -bk(\gamma(0))+|k_*-k(\gamma(0))|+|k(y)-k_*|
 \ge -bk_*+|k(y)-k_*|\ge1-\sigma(b+k(y))-C/\tau .
\]
Since \(\theta_\e=([1/\e],0)\), \eqref{two-well} gives
\[
 \begin{aligned}
 W^\e(a)&=\varphi(\theta_\e+a)+\mathcal T_{1/\e}[-B(1/\e)k](a_2)\\
        &=\varphi(\theta_\e+a)+1-|B(1/\e)+k(a_2)|+O_A(\e).
 \end{aligned}
\]
At the two limiting phases \(B(1/\e)\to1\) and \(B(1/\e)\to0\), respectively. Both are attained, along \(\e=1/N\) and \(\e=1/(N+1/2)\). Both waveforms attain the minimum \(-1\) on a cell. The simple zero of \(k\) at \(1/4\) gives the corner. Their translated difference ranges from \(-1\) to \(1\), which proves the distance formula.
\end{exampleproof}

\examplehead{\(m\) distinct heights at one limiting phase}\label{eg-startheight}
\examplemodel Let \(n=1\). For an integer \(m\ge2\) and any \(t>0\), take \(x=m\). The mean velocity from \(z=1\) is \(q_1=(m-1)/t\). Let \(\psi(y)=\cos(2\pi(y-\rho))\) with \(\rho\) irrational, and take
\[
 H(y,p)=\tfrac12|p-\psi'(y)|^2,\qquad
 g(z)=q_1(z-1)+K|z-1|,\qquad K>\|\psi'\|_\infty .
\]
\exampleconclusion At phase \(0\) the limit set consists of \(m\) vertical translates of \(\psi\), with distinct heights,
\begin{equation}\label{finite}
 \mathcal W_0=\{\psi(\cdot)-\psi(j/m):0\le j<m\}.
\end{equation}
\begin{exampleproof}
Here \(L(y,q)=q^2/2+\psi'(y)q\). The boundary term and the straight path give
\begin{equation}\label{gauge-action}
 A_\tau(Y,X)=\frac{(X-Y)^2}{2\tau}+\psi(X)-\psi(Y),\qquad \beta(q)=q^2/2 .
\end{equation}
Thus \(g(1+d)+(x-1-d)^2/(2t)=tq_1^2/2+K|d|+d^2/(2t)\). The minimizing start is \(1\) and \(D_xu(x,t)=q_1\). At \(x+\e a\) compare the microscopic cost from \(1+d\) with the cost from \(1\). Their difference is at least
\[
 \frac{d^2}{2t}+\big(K-\|\psi'\|_\infty-\e|a|/t\big)|d| .
\]
The effective costs satisfy the same bound with \(\|\psi'\|_\infty\) omitted. Thus on each fixed ball, for small \(\e\),
\[
 W^\e(a)=\psi(\theta_\e+a)-\psi(1/\e).
\]
The possible starting phases are exactly
\[
 \{\alpha\in\T:m\alpha=0\}=\{[j/m]:0\le j<m\},\qquad
 1/\e=N+j/m\ \Longrightarrow\ [m/\e]=0 .
\]
Equality \(\psi(j/m)=\psi(l/m)\) forces \((j-l)/m\in\Z\) or \((j+l)/m-2\rho\in\Z\). Irrationality excludes the latter. Thus the heights \(-1-\psi(j/m)\) are distinct.
\end{exampleproof}

\examplehead{\(m\) distinct normalized shapes at one limiting phase}\label{eg-startshape}
\examplemodel Let \(n=2\). For an integer \(m\ge2\), take \(t=1/(m+1)\) and \(x=(1-t,0)\). Fix an irrational \(\rho\) and put \(k(s)=\cos(2\pi s)\), \(B(s)=k(s-\rho)\), \(\varphi(y)=B(y_1)k(y_2)\). Take
\[
 H(y,p)=\tfrac12|p-D\varphi(y)|^2-(p_1-\partial_1\varphi(y))-\tfrac12|k'(y_2)|^2,\qquad
 g(z)=K|z_1-1|,\qquad K>1+\|B'\|_\infty .
\]
\exampleconclusion At phase \(0\) there are \(m\) limiting waveforms with pairwise distinct normalized shapes,
\[
 \mathcal W_0=\{v_{B(j/m)}:0\le j<m\},\qquad
 v_b(y)=\varphi(y)+1-|b+k(y_2)|.
\]
\begin{exampleproof}
The horizontal kinetic cost in \(L\) is \((q_1+1)^2/2\). After the boundary term is removed, the vertical cost is the one in Example~\ref{eg-terminal}. Thus
\[
 2\beta(q)\ge(q_1+1)^2+q_2^2,\qquad
 2\beta(q_1,0)=(q_1+1)^2 .
\]
At \(x+\e a\), moving the first starting coordinate from \(1\) to \(1+d\) increases the microscopic cost by at least
\[
 (K-\|B'\|_\infty-\e|a_1|/t)|d|+d^2/(2t).
\]
On \(B_A\), \(z_1=1\) for small \(\e\). The effective minimum at \((1,\e a_2)\) equals \(\e^2a_1^2/(2t)\), exactly the horizontal kinetic cost. Consequently \eqref{two-well} gives
\[
 \begin{aligned}
 W^\e(a)&=\varphi(\theta_\e+a)+\mathcal T_{t/\e}[-B(1/\e)k](a_2)\\
        &=v_{B(1/\e)}(\theta_\e+a)+O_A(\e/t).
 \end{aligned}
\]
The relation \(m/\e=(m+1)x_1/\e\) forces every limiting starting phase into \(\{[j/m]:0\le j<m\}\) when \([x_1/\e]\to0\). Conversely,
\[
 \frac1\e=(m+1)(N+j/m)
 \quad\Longrightarrow\quad
 \frac{x_1}{\e}=mN+j,\qquad [1/\e]=[j/m].
\]
The \(B(j/m)\) are distinct by Example~\ref{eg-startheight}. They can be recovered independently of height, since
\[
 v_b(0,1/2)-v_b(0,0)=2(b-B(0)).\qedhere
\]
\end{exampleproof}

\examplehead{Infinitely many waveforms at one limiting phase}\label{eg-slope}
\examplemodel Let \(n=1\) and \((x,t)=(0,1)\). Put \(\psi(y)=-\cos(2\pi y)\). For \(0<r\le1\) set \(\lambda(r)=1+\pi(1+\sin(\log\log(e^2/r)))\), and extend it constantly for \(r\ge1\). Take
\[
 H(y,p)=\tfrac12|p-\psi'(y)|^2,\qquad
 g(0)=0,\quad g(z)=|z|\lambda(|z|)\ (z\ne0).
\]
\exampleconclusion At \(x=0\) the phase is zero for every \(\e\). The limiting waveforms are the vertical translates
\[
 \mathcal W_0=\{\psi+c:\ m(1)\le c\le1\},\qquad
 m(s)=\min_{0\le r\le1/2}\{sr+\cos(2\pi r)\}.
\]
\begin{exampleproof}
Since \(r|\lambda'(r)|\le\pi/\log(e^2/r)\) for \(0<r<1\), \(g\) is Lipschitz. The inequality \(g(z)\ge|z|\) gives \(M=\{0\}\) and \(u(\e a,1)=\e^2a^2/2\) on bounded sets for small \(\e\). Using \eqref{gauge-action} with \(Y=z/\e\), and taking the product at \(Y=0\) to be zero, gives
\[
 W^\e(a)=\psi(a)+\inf_Y\left\{|Y|\lambda(\e|Y|)-\psi(Y)+\frac{\e}{2}(a-Y)^2\right\}
                       -\frac{\e a^2}{2}.
\]
Comparison with \(Y=0\) and \(\lambda\ge1\) bounds \(|Y|\) uniformly on \(B_A\). Uniformly for \(\delta\le |Y|\le R\),
\[
 \log\log(e^2/(\e|Y|))-\log\log(e^2/\e)
   =\log\!\left(1-\frac{\log|Y|}{\log(e^2/\e)}\right)=o(1).
\]
On \(|Y|\le\delta\) the factor \(|Y|\) bounds the error by \(2\pi\delta\). Thus \(|Y|\lambda(\e|Y|)=|Y|\lambda(\e)+o(1)\) uniformly for \(0<|Y|\le R\). The quadratic term is \(O_A(\e)\) on this bounded set. In the remaining minimum, \(r=\dist(Y,\Z)\in[0,1/2]\) preserves the cosine and reduces the linear cost. We obtain
\[
 W^\e(a)=\psi(a)+m(\lambda(\e))+o_A(1).
\]
The cluster set of \(\lambda(\e)\) is \([1,1+2\pi]\). For \(s'\ge s\), comparison at a minimizer for \(s\) gives
\[
 0\le m(s')-m(s)\le(s'-s)/2,\qquad
 m(1)\le\tfrac12+\cos\pi=-\tfrac12,\qquad m(1+2\pi)=1 .
\]
The last equality follows from \(\cos(2\pi r)\ge1-2\pi r\) and the test \(r=0\). Therefore the heights fill \([m(1)-1,0]\).
\end{exampleproof}

\subsection{Nonperiodic waveforms}\label{ex-aperiodic}

\examplehead{A limiting waveform with no nonzero period}\label{eg-aperiodic}
\examplemodel Let \(n=2\) and \((x,t)=(0,1)\). Fix \(0<R<1/4\), choose \(0\le F_0\in C_c^\infty((0,R))\) with \(F_0\not\equiv0\), and put \(F(y)=\sum_{i\in\Z^2}F_0(|y-i|)\). Take
\[
 H(y,p)=\tfrac12(|p|^2-F(y)^2),\qquad
 g(z)=K|z|,\qquad K>\|F\|_\infty .
\]
\exampleconclusion Define \(d(Y,X)=\inf_\gamma\int F(\gamma)|\dot\gamma|\) over paths from \(Y\) to \(X\). Then
\[
 D_xu(0,1)=0,\qquad W^\e\to W=d(0,\cdot)\in S_0,\qquad
 \inf_{v\in C_0}\|W-v\|_\infty=c_0:=\int_0^R F_0(s)\dd s>0 .
\]
The limit has no nonzero period.
\begin{exampleproof}
The conjugate is \(L=(|q|^2+F^2)/2\). Half-integer horizontal and vertical lines have zero potential. Motion along these lines gives \(\beta(q_i e_i)=q_i^2/2\). For \(q\ne0\), write \(q\) as a convex combination of \(|q|_1\operatorname{sgn}(q_i)e_i\) with weights \(|q_i|/|q|_1\). Jensen's inequality for the kinetic term and convexity of \(\beta\) give
\[
 |q|^2/2\le\beta(q)\le |q|_1^2/2,\qquad M=\{0\},\qquad
 0\le u(x',1)\le |x'|_1^2/2,\qquad D_xu(0,1)=0 .
\]
Since \(d(0,Y)\le K|Y|\) and \(d(Y,a)\le A_{1/\e}(Y,a)\), the triangle inequality gives
\[
 d(0,a)\le\inf_Y\{K|Y|+A_{1/\e}(Y,a)\}\le A_{1/\e}(0,a)\longrightarrow d(0,a).
\]
On a path of finite length \(l\) and weighted length \(D\), travel at speed \(\sqrt{F^2+\delta^2}\). Travel time is at most \(l/\delta\) and action at most \(D+\delta l\). Waiting at the origin costs zero, so \(\limsup_{\tau\to\infty}A_\tau(0,a)\le D+\delta l\). Send \(\delta\downarrow0\) and take the infimum over paths. Since \(u(\e a,1)/\e=O_A(\e)\), Proposition~\ref{waveform-compactness} gives \(W^\e\to W\) locally uniformly, and \eqref{entire} yields \(W\in S_0\).

Put \(J(r)=\int_0^r F_0(s)\dd s\), so \(J(R)=c_0\). On every segment inside \(B_R(i)\),
\[
 \int_s^t F(\gamma)|\dot\gamma|\dd r
 \ge\left|\int_s^t\frac{\dd}{\dd r}J(|\gamma(r)-i|)\dd r\right|
 =|J(|\gamma(t)-i|)-J(|\gamma(s)-i|)|.
\]
Radial segments attain equality. Outside the disks any two boundary points can be joined at zero cost. To reach a different disk, one must first pay \(c_0\) to leave the disk at the origin. Thus
\[
 W(a)=\begin{cases}
 J(|a|),& |a|<R,\\
 2c_0-J(|a-i|),&|a-i|<R,\quad i\in\Z^2\setminus\{0\},\\
 c_0,&a\notin\bigcup_{i\in\Z^2}B_R(i).
 \end{cases}
\]

If \(b\ne0\) were a period, \(W(kb)=W(0)=0\) for every \(k\in\N\), whereas \(W\ge c_0\) on \(\{|a|\ge R\}\). At \(e_1=(1,0)\) we have \(W(e_1)-W(0)=2c_0\), so every periodic \(f\) satisfies \(\|W-f\|_\infty\ge c_0\). A periodic corrector attaining the bound is
\begin{equation}\label{radial-corrector}
 v_0(y)=c_0+J\big(\dist(y,\Z^2)\big),\qquad |Dv_0|=F,\qquad
 \|W-v_0\|_\infty=c_0 .
\end{equation}
Indeed \(J\) is constant near zero and beyond the support of \(F_0\), so \(v_0\) is smooth across the centers and the cell boundaries. Since \(\min\beta=0\), \(h(0)=0\) and \(v_0\in C_0\).
\end{exampleproof}

\examplehead{A gap for finite minima of periodic correctors at the unique momentum}\label{eg-periodic-envelopes}
\examplemodel Let \(n=3\), \((x,t)=(0,1)\), and write \((y,s)\in\R^2\times\R\). Use the planar potential \(F\), distance \(d\), and constants \(K,c_0\) of Example~\ref{eg-aperiodic}. For \(\lambda\in\R\), \(\kappa\ge0\), put \(b(y)=\kappa\cos(2\pi y_1)\) and
\[
 \begin{aligned}
 H((y,s),p)&=\tfrac12\big(|p|^2-F(y)^2\big)+b(y)(p_3-\lambda),\\
 g(z,r)&=K|z|+\lambda r .
 \end{aligned}
\]

\exampleconclusion The effective solution is differentiable at \((0,1)\), with \(p=D_xu(0,1)=(0,0,\lambda)\). With \(I=[\lambda-\kappa,\lambda+\kappa]\), the minimizing starts and their momenta satisfy
\[
 M=\{(0,-q_3):q_3\in I\},\qquad
 \partial\beta(0,q_3)=\{p\}\quad (q_3\in I).
\]
Thus \(M\) is a singleton for \(\kappa=0\) and a segment for \(\kappa>0\). For every \(\kappa\), \(W^\e\to W\in S_p\) locally uniformly, with \(W(a',a_3)=d(0,a')\). For every \(A>1\), finite minima of periodic correctors at \(p\) satisfy
\begin{equation}\label{periodic-envelope-gap}
 \lim_{\e\to0^+}\inf_{\substack{m\ge1\\v_1,\ldots,v_m\in C_p}}
  \left\|W^\e-\min_{1\le i\le m}v_i\right\|_A
       =\inf_{v\in C_p}\|W-v\|_A=c_0>0 .
\end{equation}

\begin{exampleproof}
Let \(u_\perp^\e,u_\perp\) be the planar solutions in Example~\ref{eg-aperiodic}. Substitution at \(p_3=\lambda\) in the microscopic equation and passage to the homogenized limit give
\[
 \begin{aligned}
 u^\e(y,s,t)&=u_\perp^\e(y,t)+\lambda s-\tfrac12\lambda^2 t,\\
 u(y,s,t)&=u_\perp(y,t)+\lambda s-\tfrac12\lambda^2 t .
 \end{aligned}
\]
Thus \(u(0,1)=-\lambda^2/2\), \(D_xu(0,1)=p\) and \(W^\e(a',a_3)\to d(0,a')\). Equation~\eqref{entire} at phase zero gives \(W\in S_p\).

Write the velocity as \(q=(q',q_3)\in\R^2\times\R\) and set \(\widetilde\beta(q',q_3)=\beta(q',q_3)-\lambda q_3+\lambda^2/2\). The corresponding Lagrangian is
\[
 L((y,s),(q',q_3))-\lambda q_3+\lambda^2/2
   =\tfrac12\big(|q'|^2+F(y)^2+|q_3-\lambda-b(y)|^2\big).
\]
On a path of mean velocity \(q=(q',q_3)\),
\[
 \frac1\tau\int_0^\tau|\dot s-\lambda-b(y)|^2\dd r
 \ge\left|q_3-\lambda-\frac1\tau\int_0^\tau b(y)\dd r\right|^2
 \ge\dist(q_3,I)^2 .
\]
Jensen's inequality in the planar coordinates and \eqref{action-defect} give
\(2\widetilde\beta(q',q_3)\ge|q'|^2+\dist(q_3,I)^2\).
For \(q'=0\), fix \(y_2=1/2\), choose \(y_1\) so that \(\lambda+b(y)\) is nearest to \(q_3\), and set \(\dot s=q_3\). Then \(F=0\) and equality holds. Consequently
\[
 \widetilde\beta(0,q_3)=\tfrac12\dist(q_3,I)^2,\qquad
 g(z,r)+\beta(-z,-r)=K|z|+\widetilde\beta(-z,-r)-\lambda^2/2 .
\]
The minimizers satisfy \(z=0,\ -r\in I\), and \(h(p)=\lambda^2/2-\min\widetilde\beta=\lambda^2/2\).

Fix \(q_3\in I\) and \(\widetilde p\in\partial\widetilde\beta(0,q_3)\). Differentiating \(\widetilde\beta(0,\cdot)\) gives \(\widetilde p_3=0\), including at both endpoints of \(I\). For the planar components, take \(\dot s=\lambda+b(y)\). Along the two lines with \(F=0\), over a whole number of periods,
\[
 \begin{array}{c|cc}
 y(r)&\tau^{-1}\int_0^\tau\dot s\dd r&
 \tau^{-1}\int_0^\tau(L-\lambda\dot s+\lambda^2/2)\dd r\\ \hline
 (q_1r,1/2)&\lambda&q_1^2/2\\
 (1/2,q_2r)&\lambda-\kappa&q_2^2/2
 \end{array}
\]
for nonzero \(q_1,q_2\) on the respective paths. The action bound and the lower bound just proved give
\[
 \widetilde\beta(q_1 e_1,\lambda)=\tfrac12q_1^2,\qquad
 \widetilde\beta(q_2 e_2,\lambda-\kappa)=\tfrac12q_2^2 .
\]
The supporting inequality at \((0,q_3)\) therefore gives \(q_i\widetilde p_i\le q_i^2/2\) for both signs of \(q_i\), \(i=1,2\). Hence \(\widetilde p=0\), which proves \(\partial\beta(0,q_3)=\{p\}\).

The planar formula gives \(W(0)=0\) and \(W(e_1)=2c_0\). Every \(\Z^3\)-periodic function \(V\) has \(V(0)=V(e_1)\), so
\[
 2c_0=W(e_1)-W(0)\le 2\|W-V\|_A\qquad(A>1).
\]
This applies to \(V=\min_i v_i\) with \(v_i\in C_p\), and to differences of two such minima. For the upper bound extend \(v_0\) from \eqref{radial-corrector} constantly in \(s\). Then
\[
 H((y,s),p+Dv_0)=\tfrac12\big(|Dv_0|^2+\lambda^2-F^2\big)
              =h(p),\qquad \|W-v_0\|_\infty=c_0 .
\]
For every \(m\ge1\), using \(v_0\) in all branches gives
\[
 c_0-\|W^\e-W\|_A
 \le\inf_{v_1,\ldots,v_m\in C_p}\|W^\e-\min_i v_i\|_A
 \le c_0+\|W^\e-W\|_A .
\]
This proves \eqref{periodic-envelope-gap} uniformly in \(m\). The same limit holds in \eqref{shock-comparison} with all slopes equal to \(p\) and periodic correctors, since \(\bar U^\e(a,0)\to p\cdot a\) uniformly on \(B_A\).
\end{exampleproof}

\subsection{Slow convergence and a nonvanishing residual}\label{ex-residual}

\examplehead{Logarithmic decay of the distance to the limit set}\label{eg-logarithm}
\examplemodel Let \(n=1\) and \((x,t)=(0,1)\). With \(\psi(y)=-\cos(2\pi y)\), take
\[
 H(y,p)=\tfrac12|p-\psi'(y)|^2,\qquad
 g(0)=0,\qquad g(z)=\frac{|z|}{\log(e/|z|)}\quad(0<|z|\le1/2).
\]
Use the tangent line at \(1/2\) for \(z>1/2\) and extend evenly to \(z<-1/2\). Then \(g\in C^1\) is globally Lipschitz.
\exampleconclusion The effective solution is differentiable at the target with \(p=0\). Its only limiting waveform is \(v=\psi-1\in C_0\), and for every fixed \(A>0\),
\[
 \|W^\e-v\|_A\asymp_A\frac1{\log(1/\e)} .
\]
\begin{exampleproof}
By \eqref{gauge-action}, \(\beta(q)=q^2/2\) and \(h(0)=0\). The effective cost at zero is \(g(z)+z^2/2\), so \(M=\{0\}\). Testing \(z=0\) gives \(0\le u(y,1)\le y^2/2\), hence \(D_xu(0,1)=0\). The function \(v=\psi-1\) belongs to \(C_0\) because \(H(y,v')=0\). The action formula also gives
\[
 W^\e(a)-v(a)=
 \inf_Y\left\{\frac{g(\e Y)}{\e}+\frac{\e}{2}(a-Y)^2+1-\psi(Y)\right\}
             -\frac{u(\e a,1)}{\e}.
\]
The terms inside braces are nonnegative. Testing \(Y=1/2\) gives
\[
 -\e A^2/2\le W^\e(a)-v(a)
   \le g(\e/2)/\e+\tfrac{\e}{2}(A+1/2)^2,\qquad |a|\le A.
\]
For the lower bound at \(a=0\), \(|Y|\le1/4\) implies \(1-\psi(Y)\ge1\), while \(|Y|\ge1/4\) gives \(g(\e Y)\ge g(\e/4)\). Hence
\[
 W^\e(0)-v(0)\ge\min\{1,g(\e/4)/\e\}.
\]
Since \(g\) increases with \(|z|\) and \(g(c\e)/\e=c/\log(e/(c\e))\) for \(c=1/4,1/2\), the two estimates give, for small \(\e\),
\[
 \frac{1}{4\log(4e/\e)}
  \le \|W^\e-v\|_A
  \le \frac{1}{2\log(2e/\e)}+C_A\e .\qedhere
\]
\end{exampleproof}

\examplehead{A nonvanishing residual at a periodic limit}\label{eg-residual}
\examplemodel Let \(n=1\), \(x=0\), and \(t>0\) be arbitrary. Let \(F\ge0\) be smooth and one-periodic, zero on \([0,1/4]\) and positive on an open interval. Choose a nonnegative smooth cutoff \(\chi\) of compact support, equal to one near zero, and take
\[
 H(y,p)=\tfrac12(p^2-F(y)^2),\qquad
 g(0)=0,\qquad g(z)=\chi(z)z^2(1+\sin(1/z))\quad(z\ne0).
\]
Scale \(F\) so that \(m=\int_0^1 F(y)\dd y>\Lip g\).
\exampleconclusion Write \(Z=\{F=0\}\) and \(v(a)=\min_{y\in Z}|\int_y^a F(r)\dd r|\). For every \(t>0\),
\[
 D_xu(0,t)=0,\qquad W^\e\to v\in C_0,\qquad
 \liminf_{\e\to0^+}\operatorname{Res}_{\e,1}(W^\e)\ge\tfrac12 .
\]
\begin{exampleproof}
For \(|p|\le m\), take the periodic primitive \(w\) of \(p(F/m-1)\). It satisfies
\[
 H(y,p+w')=\tfrac12 F(y)^2(p^2/m^2-1)\le0 .
\]
This gives \(h(p)\le0\). At a differentiability point of a corrector in \((0,1/4)\), the cell equation gives \(h(p)\ge0\). Thus \(h=0\) on \([-m,m]\). Since \(\Lip g<m\), every test gradient of \(g\) lies in this interval, so \(u(\cdot,t)=g\) and \(D_xu(0,t)=0\).

With \(\tau=t/\e\), the value formula reads
\[
 \frac{u^\e(\e a,t)}{\e}=\min_Y\{g(\e Y)/\e+A_\tau(Y,a)\}.
\]
Choose \(y\in Z\) attaining \(v(a)\) with \(|a-y|\le1\). Wait at \(y\), then travel at speed \(\sqrt{F^2+\tau^{-2}}\) as in Example~\ref{eg-terminal}. For \(|a|\le A\),
\[
 \frac{u^\e(\e a,t)}{\e}\le\frac{g(\e y)}{\e}+v(a)+\tau^{-1}
 \le v(a)+O_A(\e)+\tau^{-1}.
\]
Conversely, \(g\ge0\) and the upper bound give \(\int_0^\tau F(\gamma)^2\dd s\le C_A\) on a minimizer. Choose \(s\) with \(F(\gamma(s))\le(C_A/\tau)^{1/2}\). By continuity and periodicity of \(v\) and the triangle inequality for the weighted length,
\[
 v(\gamma(s))\le\max_{\{F\le (C_A/\tau)^{1/2}\}}v=o(1),\qquad
 A_\tau(\gamma(0),a)\ge \int_s^\tau F(\gamma)|\dot\gamma|\dd r
                  \ge v(a)-v(\gamma(s)).
\]
Subtracting \(g(\e a)/\e=O_A(\e)\) gives \(W^\e\to v\) locally uniformly. Equation~\eqref{entire} at \(p=0\) gives \(v\in C_0\).

On \(I=(1/8,1/4)\), the straight path from zero to \(\e a\) stays in the zero-potential interval. Along a minimizing path \(\gamma\) in the rescaled value formula, \(L=e(\gamma)+F^2\). At differentiability points of the microscopic value,
\[
 0\le u^\e(\e a,t)\le\frac{\e^2a^2}{2t},\qquad
 \tfrac12|D_xu^\e(\e a,t)|^2=e(\gamma)\le\frac{u^\e(\e a,t)}t
                        \le\frac{\e^2a^2}{2t^2}.
\]
For almost every \(a\in I\), the preceding estimate gives
\[
 D_aW^\e(a)=D_xu^\e(\e a,t)-g'(\e a)
 =\cos(1/(\e a))+O_t(\e).
\]
The interval \((4/\e,8/\e)\) contains a whole period for small \(\e\), so the cosine has essential supremum one on \(I\). Since \(F=0\) there,
\[
 \operatorname*{ess\,sup}_{a\in I}H(a,D_aW^\e(a))
     =\tfrac12\|D_aW^\e\|_{L^\infty(I)}^2\longrightarrow\tfrac12 .
\]
On \(I\) the microscopic value is locally semiconcave and \(g(\e\,\cdot)\) is smooth. Each differentiability point of \(W^\e\) therefore admits an upper test with derivative \(D_aW^\e\). The viscosity upper bound in the definition of \(\operatorname{Res}_{\e,1}\) gives the claim.
\end{exampleproof}

\subsection{Waveform selection by the initial data}\label{ex-selection}

\examplehead{Fractional durations and Lipschitz data}\label{eg-lipselection}
\examplemodel Let \(n=2\) and \((x,t)=((\sqrt2,0),1)\). Put \(k(y)=\cos(2\pi y)\), \(\varphi(y)=k(y_1)k(y_2)\), and \(b=\sqrt2-1\). For \(r\in\{0,1\}\), take
\[
 H(y,p)=\tfrac12|p-D\varphi(y)|^2+b(p_1-\partial_1\varphi(y))-\tfrac12|k'(y_2)|^2,\qquad
 g_r(z)=K|z_1-r|,\qquad K>1+\|k'\|_\infty .
\]
\exampleconclusion Fix a terminal phase \(\theta=(\theta_1,0)\). For \(0\le s\le1\), set
\[
 W_s(a)=\varphi(\theta+a)+1-|k(s)+k(a_2)| .
\]
At this phase the two limit sets are
\[
 \mathcal W_\theta=
 \begin{cases}
 \{W_0\},&g=g_0,\\
 \{W_s:0\le s\le1\},&g=g_1.
 \end{cases}
\]
In \eqref{all-lip-test}, the fraction \(s\) selects \(W_s\) for \(g_1\). As \(s\) ranges over \([0,1/2]\), the shapes for \(g_1\) vary continuously and are pairwise distinct. Sampling only integer durations gives the single limit \(W_0\) for both data.

\begin{exampleproof}
The Lagrangian is \(L=((q_1-b)^2+q_2^2+|k'(y_2)|^2)/2+D\varphi(y)\cdot q\). Thus \(2\beta(q)\ge(q_1-b)^2+q_2^2\), with equality at \(q_2=0\) by horizontal motion at a zero of \(k'\). In the microscopic value formula \eqref{values} at \(x+\e a\), the difference of the costs from \((r+d,z_2)\) and \((r,z_2)\) before division by \(\e\) is at least
\[
 (K-\|k'\|_\infty-|1-r+\e a_1|)|d|+d^2/2.
\]
For bounded \(a\) and small \(\e\) the microscopic start has first coordinate \(r\). The effective minimum is attained at \((r,\e a_2)\) by the bound on \(\beta\). Its value is \((1-r+\e a_1)^2/2\), which cancels the horizontal kinetic cost. The vertical action and \eqref{two-well} give
\[
 \begin{aligned}
 W^\e(a)
 &=\varphi(\theta_\e+a)
   +\mathcal T_{1/\e}[-k(r/\e)k](a_2)\\
 &=\varphi(\theta_\e+a)+1-|k(r/\e)+k(a_2)|+O_A(\e).
 \end{aligned}
\]
Fix \(s\in[0,1]\). Since \(\sqrt2\) is irrational, choose \(N_j\to\infty\) with \([\sqrt2 N_j]\to[\theta_1-\sqrt2s]\). Then
\[
 \e_j=\frac1{N_j+s}
 \quad\Longrightarrow\quad
 \theta_{\e_j}\to\theta,\qquad [r/\e_j]=[rs],\qquad
 W^{\e_j}\to W_{rs}.
\]
Conversely every sequence in \eqref{all-lip-test} with fraction \(s\) has this same limit. The inequality \(\|W_s-W_{s'}\|_\infty\le|k(s)-k(s')|\) gives continuity. Since
\[
 W_s(0,1/2)-W_s(0,0)=2\big(k(s)-k(\theta_1)\big),
\]
the shapes are distinct on \([0,1/2]\) even modulo additive constants.
\end{exampleproof}

\examplehead{Integer sampling and smooth data}\label{eg-smoothselection}
\examplemodel Let \(n=1\) and \((x,t)=(1/2,1)\). Put \(F(y)=\sin^2(\pi y)\) and take
\[
 H(y,p)=\tfrac12\big(p^2-F(y)^2\big),\qquad
 g_p(z)=p z,\qquad 0\le p\le1/4.
\]
\exampleconclusion The phase \(\theta=1/4\) is attainable. Put \(J(y)=\int_0^yF(s)\dd s\), \(m=J(1)=1/2\). For \(|p|\le1/4\), define \(D_p\) on \([0,1]\) and extend it periodically,
\[
 D_p(y)=\min\{J(y)-p y,\ m-J(y)+p(1-y)\},\qquad
 v_p=D_p+\min_{\T}D_{-p}.
\]
For the data \(g_p\), \(0\le p\le1/4\), the integer traces satisfy
\[
 b^{1/N}(x,\cdot)\longrightarrow v_p\quad\text{uniformly on }\T,\qquad
 \mathcal W_\theta=\{v_p(\theta+\cdot)\}.
\]

The physical phases \([xN]\) take only the values \(0,1/2\). As the initial slope \(p\) varies, the corner of the corrector moves continuously, with position \(y_p\) given by \(2J(y_p)=m+p\).

\begin{exampleproof}
The two branches of \(D_p\) meet at \(2J(y_p)=m+p\). Their derivatives agree across the period boundary. At the corner,
\[
 D_p'(y_p-)=F(y_p)-p>-F(y_p)-p=D_p'(y_p+).
\]
Every upper test has slope \(\xi\) between these values, hence \(H(y_p,p+\xi)\le0\). No lower test exists there. Elsewhere \(p+D_p'=\pm F\), so \(h(p)=0\), \(D_p\in C_p\), and \(u(y,t)=p y\).

For any macroscopic endpoint \(x'\) and terminal phase \(\eta\), put \(z=x'+\e(Y-\eta)\) in \eqref{endpoint-function}. Since \(u(x',1)=p x'\), the linear cost \(p(Y-\eta)\) is the integral of \(-p\dot\gamma\) over the path. Thus
\[
 b^\e(x',\eta)=\inf_{\gamma(\tau)=\eta}\int_0^\tau
       \left[\tfrac12\big(\dot\gamma^2+F(\gamma)^2\big)-p\dot\gamma\right]\dd r,
       \qquad \tau=1/\e .
\]

For \(y\in[0,1]\), the weighted cost from an integer \(l\) to \(y\) satisfies
\[
 \int(F(\gamma)|\dot\gamma|-p\dot\gamma)\dd r
 \ge |J(y)-lm|-p(y-l)
 =\begin{cases}
 J(y)-py-l(m-p),&l\le0,\\
 m-J(y)+p(1-y)+(l-1)(m+p),&l\ge1 .
 \end{cases}
\]
A monotone arc attains equality. Since \(m\pm p>0\), minimizing over \(l\) gives \(D_p(y)\). Reversing the arc gives \(D_{-p}(y)\) for travel to \(\Z\).

First follow an arc realizing \(\min D_{-p}\) to an integer, wait there, then follow one realizing \(D_p(\eta)\). For the speed \(w=\sqrt{F^2+4/\tau^2}\), the excess over the weighted cost per unit length is
\[
 \frac{w^2+F^2}{2w}-F=\frac{(w-F)^2}{2w}\le1/\tau.
\]
The two arcs have total length at most two and take at most \(\tau\) units of time. Hence \(b^\e(x',\eta)\le v_p(\eta)+2/\tau\).

For the lower bound, use
\[
 \tfrac12(\dot\gamma^2+F^2)-p\dot\gamma
 \ge (1-|p|/m)\tfrac12(\dot\gamma^2+F^2)+p(F/m-1)\dot\gamma .
\]
The last term integrates to a bounded endpoint difference because \(F/m-1\) has mean zero. Since \(1-|p|/m\ge1/2\), a minimizing path satisfies
\[
 \int_0^\tau F(\gamma)^2\dd r\le C,\qquad
 \min_{0\le r\le\tau}F(\gamma(r))\le C\tau^{-1/2}.
\]
At such a time \(r\), take the nearest integer \(l\) to \(\gamma(r)\). The bound \(F(y)\ge4\dist(y,\Z)^2\) gives \(|\gamma(r)-l|\le C\tau^{-1/4}\). Insert a segment to \(l\) and back in the weighted cost. The two \(p\)-terms cancel on this detour, so
\[
 \begin{aligned}
 \min D_{-p}+D_p(\eta)
 &\le\int_0^\tau\big(F(\gamma)|\dot\gamma|-p\dot\gamma\big)\dd s
        +2|J(\gamma(r))-J(l)|\\
 &\le b^\e(x',\eta)+C\tau^{-1/4}.
 \end{aligned}
\]
Combining both bounds gives, uniformly in \(x',\eta,p\),
\[
 b^\e(x',\eta)=v_p(\eta)+O(\e^{1/4}).
\]
Taking \(\e=1/N\) gives the trace limit. The scales \(1/\e=2N+1/2\) reach phase \(\theta\), and \eqref{endpoint-function} gives \(W^\e\to v_p(\theta+\cdot)\) along every sequence with \(\theta_\e\to\theta\). Since \(J\) is strictly increasing on \([0,1]\), \(y_p\) is continuous and strictly increasing. The formula for \(D_p\) gives uniform continuity of the family in \(p\).
\end{exampleproof}

\subsection{Waveforms at a shock}\label{ex-shock}

\examplehead{A shock limit at positive distance from bounded cell solutions}\label{eg-shock}
\examplemodel Let \(n=1\), \(x\ne0\), and \(t=1\). For \(0<2\pi\delta<1\), set \(\chi(y)=\delta\sin(2\pi y)\) and
\[
 H(y,p)=\frac{p^2}{2(1+\chi'(y))^2},\qquad
 g(z)=\tfrac12 e^{1-(z-x)^2}.
\]
\exampleconclusion The incoming momenta are \(\pm1\). At every attainable phase \(\mathcal W_\theta=\{W_\theta\}\), where
\[
 W_\theta(a)=|a|-|a+\chi(\theta+a)|-\delta,\qquad
 \|W^\e-W_{\theta_\e}\|_A\le C_A\e .
\]
The half-period translation can change the shape, with \(\|W_{1/2}-W_0(1/2+\cdot)\|_\infty=2\delta\). For a single bounded cell solution, the approximation error satisfies
\[
 \inf_{p\in\R,\ v\in S_p}\|W_0-v\|_{L^\infty(B_2)}\ge\delta .
\]
\begin{exampleproof}
The conjugate is \(L(y,q)=(1+\chi'(y))^2q^2/2\). The change of variable \(s=y+\chi(y)\) is increasing. Straight paths in this coordinate give
\[
 A_\tau(Y,X)=\frac{(X+\chi(X)-Y-\chi(Y))^2}{2\tau},\qquad
 \beta(q)=q^2/2 .
\]
For the mean velocity \(q_z=x-z\), the effective objective minus one is \(F(q_z)\), where \(F(q)=(e^{1-q^2}+q^2)/2-1\). Since \(F'(q)=q(1-e^{1-q^2})\) and \(F''(\pm1)=2\), its only minima are \(\pm1\), both of value zero. Thus \(u(x,1)=1\), \(M=\{x-1,x+1\}\), and the incoming momenta are \(p=\pm1\). With \(b=a+\chi(\theta_\e+a)-\chi(z/\e)\), the centered microscopic cost from \(z\), in units of \(\e\), is
\[
 F(q_z)/\e+q_z b+\e b^2/2 .
\]
For \(|a|\le A\), localization puts a minimizing \(q_z\) near one of \(p=\pm1\). Since \(F(q_z)\ge c|q_z-p|^2\) there and \(|b|\le A+2\delta\),
\[
 \begin{aligned}
 F(q_z)/\e+q_z b+\e b^2/2
 &\ge p\big(a+\chi(\theta_\e+a)\big)-\delta
           +c|q_z-p|^2/\e-|b|\,|q_z-p|\\
 &\ge p\big(a+\chi(\theta_\e+a)\big)-\delta-C_A\e .
 \end{aligned}
\]
Conversely, for each \(p=\pm1\) choose \(z\in\e(\Z+p/4)\) nearest to \(x-p\). Then
\[
 |q_z-p|\le\e/2,\qquad p\chi(z/\e)=\delta,\qquad F(q_z)/\e=O(\e).
\]
These starts attain the lower bound up to \(O_A(\e)\). For the effective cost take \(\chi=0\) and test \(z=x-p\). Minimizing over the two signs gives
\[
 \begin{aligned}
 U^\e(a,0)&=\min_{p=\pm1}p\big(a+\chi(\theta_\e+a)\big)-\delta+O_A(\e)
           =-|a+\chi(\theta_\e+a)|-\delta+O_A(\e),\\
 \bar U^\e(a,0)&=\min_{p=\pm1}pa+O_A(\e)=-|a|+O_A(\e).
 \end{aligned}
\]
Subtracting gives the estimate for \(W_{\theta_\e}\). Whenever \(\theta_\e\to\theta\), continuity of \(\chi\) gives \(W_{\theta_\e}\to W_\theta\) locally uniformly. For an integer \(j>|a|+\delta\), the signs of both arguments of the absolute values are fixed at \(a\pm j\), giving
\[
 \lim_{j\to\infty}W_\theta(a+j)=-\chi(\theta+a)-\delta,\qquad
 \lim_{j\to\infty}W_\theta(a-j)=\chi(\theta+a)-\delta .
\]
These are the two periodic correctors \(v_p(y)=p\chi(y)-\delta\) at \(y=\theta+a\). For \(x\ne0\), every \(\theta\in\T\) is attainable and \(W_\theta(0)=-|\chi(\theta)|-\delta\) fills \([-2\delta,-\delta]\).
At \(a=-1/4\) one has \(W_{1/2}(-1/4)=0\) and \(W_0(1/4)=-2\delta\). Both waveforms take values in \([-2\delta,0]\), which proves the stated equality.

By duality \(h(p)=p^2/2\). We claim that \(S_p=C_p=\{p\chi+c:c\in\R\}\). Given \(v\in S_p\), write \(s=y+\chi(y)\) and \(U(s)=py+v(y)\). The stationary equation transforms into \(|U'|^2=p^2\), and \(U(s)-ps\) is bounded. For every \(\tau>0\), the Hopf--Lax formula gives
\[
 U(s)=\inf_r\left\{U(r)+\frac{(s-r)^2}{2\tau}\right\}+\tau p^2/2 .
\]
Thus \(U(s)-s^2/(2\tau)\) is concave. Letting \(\tau\to\infty\), \(U(s)-ps\) is bounded and concave on \(\R\), hence constant. It follows that \(v=p\chi+c\), and direct substitution proves the converse. Periodicity now gives
\[
 2\delta=W_0(-3/4)-W_0(1/4)
 \le|W_0(-3/4)-v(-3/4)|+|v(1/4)-W_0(1/4)|
 \le2\|W_0-v\|_2 .\qedhere
\]
\end{exampleproof}

\subsection{Independent variation of height and shape}\label{ex-independent}

\examplehead{Varying height at fixed shape and shape at fixed height}\label{smooth}
\examplemodel At \((x,t)=(0,1)\), use coordinates \(Y=(y,y_0,y_1,y_2,y_3,y_4)\in\R^{32}\times\R^5\) with dual momentum \(p=(p_y,p_0,p_1,p_2,p_3,p_4)\). Take
\begin{equation}\label{independent-model}
 \begin{aligned}
 H(Y,p)={}&\tfrac12\big|p-\nabla_Y[\varphi(y,y_0)\cos^2(\pi y_1)]\big|^2\\
 &-D(y)\sin(2\pi y_0)\big[p_0-\partial_{y_0}\varphi(y,y_0)\cos^2(\pi y_1)\big]\\
 &+\big[\sin^2(\pi y_2)+\cos^2(\pi y_2)\chi(y_0)\rho(y)\big]p_3
       +\sin^2(\pi y_0)p_4\\
 &-\tfrac12\big[\sin^2(\pi y_2)+\cos^2(\pi y_2)\chi(y_0)\rho(y)\big]^2 .
 \end{aligned}
\end{equation}
All coefficients are periodic. The \(C^2\) function \(0\le\rho\le1/4\) vanishes precisely on an arc with endpoints \(A,B\). The proof constructs this arc and the smooth functions \(0\le\chi\le1\), \(D\ge0\), and \(0\le\varphi\le c\) for a constant \(c>0\).

The two initial data are
\[
 g_0(Y)=k(-y_3)+\psi_0(-y_4),\qquad
 g_1(Y)=k(-y_3)+\psi_0(1+y_4).
\]
Here \(\psi_0(s)=e^{-1/s}\) for \(s>0\) and \(\psi_0(s)=0\) for \(s\le0\). Take \(k(s)=\chi_0(s)(-s^2/4+s^4)\), where the smooth cutoff \(0\le\chi_0\le1\) is supported in \((-1/3,1/3)\) and equals one near zero.
\exampleconclusion This \(C^2\) Hamiltonian satisfies \(H_{pp}=I\). Both smooth bounded data give a unique minimizing start and \(D_xu(0,1)=0\). For some \(c>0\), some normalized \(f_*\in C_0\), and a family \(\mathcal F\subset C_0\) of normalized correctors,
\[
 \mathcal W_0=
 \begin{cases}
 \{s+f_*:-c\le s\le0\},&g=g_1,\\
 \{-c+f:f\in\mathcal F\},&g=g_0,
 \end{cases}
 \qquad |\mathcal F|=2^{\aleph_0}.
\]
\begin{exampleproof}
For \(g_j\), write \(u_j\) for the effective solution and \(\widetilde b_j^\e(Y)=b^\e(0,Y)\) for the trace in \eqref{endpoint-function}. Consider the phases
\[
 Y_*=(A,1/2,0,0,0,0),\qquad Y_B=(B,0,1/2,0,0,0).
\]
The trace at \(Y_*\) has limit set \([-c,0]\) for both data. With \(g_0\), the value at \(Y_B\) fixes the limiting minimum at \(-c\), so the shape varies. With \(g_1\), subtracting the value at \(Y_*\) gives a uniformly convergent family, so only the height varies.

\smallskip\noindent\emph{The arc.}
We need an arc \(\Gamma\subset\T^{32}\) with endpoints \(A=\Gamma(0)\), \(B=\Gamma(1)\), a Lipschitz function \(U\), and a \(C^2\) function \(0\le\rho\le1/4\) satisfying
\begin{equation}\label{geo}
 \rho^{-1}(0)=\Gamma,\quad U(A)=0,\quad U(B)=4c,\qquad
 |(U\circ y)'|\le\rho(y)|\dot y|,\quad
 \operatorname{lip}U(y)\le C\dist(y,\Gamma)^7 .
\end{equation}
Here \(\operatorname{lip}U(y)=\limsup_{y'\to y}|U(y')-U(y)|/\dist(y',y)\). In a rescaled chart take the arc with sixteen complex coordinates
\[
 \Gamma_l(d)=\sum_{j\ge0,\ j\equiv l\ (\mathrm{mod}\ 16)}
      2^{-j/8}\exp(\mathrm i2^j d),\qquad 0\le d\le1,\quad 0\le l<16 .
\]
For \(\delta=|d-d'|>0\), choose \(1\le2^j\delta<2\). Splitting the sum at \(j\) gives
\[
 |\Gamma(d)-\Gamma(d')|\le
 \sum_{k\ge0}2^{-k/8}\min\{2,2^k\delta\}\le C\delta^{1/8}.
\]
In coordinate \(l=j\bmod16\), the \(j\)-th term contributes at least \(2\sin(1/2)\,2^{-j/8}\). Higher frequencies have indices \(j+16h\) and lower ones \(j-16h\). Bounding their increments by \(2\) and \(2^{j-16h}\delta\), respectively, gives
\[
 \begin{aligned}
 2^{j/8}|\Gamma_l(d)-\Gamma_l(d')|
 &\ge2\sin(1/2)-2\sum_{h\ge1}2^{-2h}-2\sum_{h\ge1}2^{-14h}\\
 &=2\sin(1/2)-2/3-2/(2^{14}-1)>0 .
 \end{aligned}
\]
Thus \(\dist(\Gamma(d),\Gamma(d'))\asymp\delta^{1/8}\) after rescaling into the chart.
The inverse parameter \(U_0\) on \(\Gamma\) satisfies \(|U_0(a)-U_0(b)|\le C\dist(a,b)^8\). Extend it by
\[
 U(y)=\min_{a\in\Gamma}\{U_0(a)+C_1\dist(y,a)^8\},\qquad C_1>256C .
\]
For a minimizer \(a\) and a nearest point \(b\in\Gamma\),
\[
 C_1\big(\dist(y,a)^8-\dist(y,b)^8\big)
 \le U_0(b)-U_0(a)\le128C\big(\dist(y,a)^8+\dist(y,b)^8\big).
\]
Hence \(\dist(y,a)\le C'\dist(y,\Gamma)\), with \(a=y\) on \(\Gamma\). Testing at the two minimizers for \(y,y'\) in opposite directions and letting \(y'\to y\) gives \(\operatorname{lip}U(y)\le8C_1(C'\dist(y,\Gamma))^7\).

Take smooth cutoffs \(0\le\chi_j\le1\), zero on \(\dist(y,\Gamma)\le2^{-j}\) and one on \(\dist(y,\Gamma)\ge2^{1-j}\), with \(|D^m\chi_j|\le C_m2^{mj}\) for \(m=1,2\). They are obtained by mollification at radius \(2^{-j}/4\) of the indicator of \(\{\dist(y,\Gamma)>3\cdot2^{-j}/2\}\). Set
\[
 j_i=20^i,\quad \delta_i=2^{-2j_i},\qquad
 \rho=C_2\sum_{j\ge1}2^{-7j}\chi_j+\sum_{i\ge1}2^{-3j_i}\chi_{j_i}.
\]
The series converge in \(C^2\) since \(\sum_j2^{-5j}+\sum_i2^{-j_i}<\infty\). For \(d_y=\dist(y,\Gamma)>0\), the first sum satisfies
\[
 \sum_{j\ge1}2^{-7j}\chi_j(y)
 \ge\sum_{2^{1-j}\le d_y,\ j\ge1}2^{-7j}\ge C^{-1}d_y^7.
\]
Choose \(C_2\) so that \(\operatorname{lip}U\le\rho\). Along every absolutely continuous curve this gives \(|(U\circ y)'|\le\rho(y)|\dot y|\) almost everywhere. Rescale \(U,\rho\) together to ensure \(\rho\le1/4\) and write \(U(B)=4c\). The sparse second sum gives the two bounds
\begin{equation}\label{tubes}
 \begin{aligned}
 \dist(y,\Gamma)\le\delta_i&\quad\Longrightarrow\quad
     \rho\le C\delta_i^7,\quad |D\rho|\le C\delta_i^6,\\
 \dist(y,\Gamma)\ge2^{1-j_i}&\quad\Longrightarrow\quad
     \rho\ge c_0 2^{-3j_i}.
 \end{aligned}
\end{equation}
For \(d_y\le\delta_i\), only \(j>2j_i\) can contribute to the first sum, and only \(h>i\) to the second. For \(m=0,1\),
\[
 |D^m\rho(y)|\le C\left(\sum_{j>2j_i}2^{-(7-m)j}
                +\sum_{h>i}2^{-(3-m)j_h}\right)
 \le C\delta_i^{7-m},
\]
since \(j_{i+1}=20j_i\). For \(d_y\ge2^{1-j_i}\) the term with \(\chi_{j_i}=1\) gives the lower bound.
A polygon inscribed in \(\Gamma\) with parameter spacing a small multiple of \(\delta_i^8\) joins \(B\) to \(A\) within \(d_y\le\delta_i\). Its \(O(\delta_i^{-8})\) edges have length at most \(\delta_i\), hence total length \(O(\delta_i^{-7})\).

\smallskip\noindent\emph{The action.}
Let \(\eta=(y,y_0,y_2,y_3,y_4)\in\T^{36}\) be the projection of \(Y\) obtained by omitting \(y_1\). Write \(J(s)=\sin^2(\pi s)\) and \(|y_0|=\dist(y_0,0)\) on \(\T\). Fix \(0<d<1/4\). Choose smooth functions with
\[
 \begin{aligned}
 &0\le\chi\le1,\quad \chi=1\text{ on }|y_0|\le d,\quad \chi^{-1}(0)=\{1/2\},\\
 &D\ge0,\quad D=0\text{ near }A,\quad D=M_0\text{ on }\{U\ge c\},\quad
    2M_0\int_{d/2}^d\sin(2\pi l)\dd l>2c,\\
 &0\le\varphi\le c,\quad \varphi(B,0)=c,\quad
    \operatorname{supp}\varphi\subset\{U>7c/2,\ |y_0|<d/2\}.
 \end{aligned}
\]
Write the two drift coefficients as
\[
 b_0=-D(y)\sin(2\pi y_0),\qquad
 b_3=J(y_2)+(1-J(y_2))\chi(y_0)\rho(y).
\]
For paths \(\gamma\) in these coordinates, define \(L=L_0+\nabla\varphi\cdot\dot\gamma\) by
\[
 2L_0=|\dot y|^2+(\dot y_0-b_0)^2+\dot y_2^2
        +(\dot y_3-b_3)^2+b_3^2+(\dot y_4-J(y_0))^2 .
\]
At \(\eta_*=(A,1/2,0,0,0)\) motion with \(\dot y_4=1\) has zero \(L_0\)-cost. The point \(\eta_B=(B,0,0,0,0)\) is a zero-cost equilibrium. Since \(L_0\ge0\), the equilibrium gives critical value zero for \(L_0\) and for \(L\).

The Legendre transform of \eqref{independent-model} is
\[
 \widetilde L=L_0+\frac{\dot y_1^2}{2}
  +\frac{\dd}{\dd s}\big[\varphi(\gamma)\cos^2(\pi y_1)\big]
 =L+\frac{\dot y_1^2}{2}-\frac{\dd}{\dd s}\big[\varphi(\gamma)J(y_1)\big].
\]
The coefficients are \(C^2\) and \(H_{pp}=I\). For a prescribed mean velocity \(q_1\) the least average kinetic cost in \(y_1\) is \(q_1^2/2\). The boundary term is bounded, so dividing the action by its duration and using \eqref{action-defect} gives
\[
 \widetilde\beta(q)=\beta(q_y,q_0,q_2,q_3,q_4)+q_1^2/2 ,
\]
where \(\beta\) corresponds to \(L\) and \(\widetilde\beta\) to \(\widetilde L\). Both data are independent of \(y_1\). Thus for each datum the two effective values at \((0,1)\) agree, and every minimizing start in \(\R^{37}\) has \(y_1=0\).

\smallskip\noindent\emph{The effective minimizing starts.}
Put \(\tau=1/\e\) and \(\langle f\rangle_I=|I|^{-1}\int_I f(s)\dd s\), with \(I=[0,\tau]\) when omitted. Write \(b_j^\e(\eta)=b^\e(0,\eta)\) for the trace of \(g_j\) in the base coordinates. In \eqref{endpoint-function} a path ending at a lift of \(\eta\) has
\[
 z=\e(\gamma(0)-\eta)=-\langle\dot\gamma\rangle,\qquad
 r=\tfrac12\langle\dot y_3\rangle,\qquad
 g_j(z)=k(2r)+\psi_j(\langle\dot y_4\rangle)
\]
where \(\psi_1(s)=\psi_0(1-s)\). To isolate the term that cancels the negative quadratic part of \(k\), complete the square in the action.
\[
 \tfrac12[(\dot y_3-b_3)^2+b_3^2]
 =\tfrac12[(\dot y_3-b_3-r)^2+(b_3-r)^2]+r\dot y_3-r^2,\qquad
 \langle r\dot y_3-r^2\rangle=r^2 .
\]
Thus
\begin{equation}\label{residual}
\begin{aligned}
 &b_j^\e(\eta)+\frac{u_j(0,1)}{\e}\\
 &\quad=\inf_{\gamma(\tau)=\eta}
  \left\{\frac{k(2r)+r^2+\psi_j(\langle\dot y_4\rangle)}{\e}
      +\varphi(\eta)-\varphi(\gamma(0))+\mathcal R\right\},\\
 &2\mathcal R=\int_0^\tau\!\big[|\dot y|^2+(\dot y_0-b_0)^2+\dot y_2^2
  +(\dot y_3-b_3-r)^2+(b_3-r)^2+(\dot y_4-J(y_0))^2\big]\dd s .
 \end{aligned}
\end{equation}
The part depending on \(r\) outside the integral is nonnegative and vanishes only at \(r=0\), since
\[
 k(2r)+r^2=(1-\chi_0(2r))r^2+16\chi_0(2r)r^4 .
\]
The cost in braces is at least \(-c\). For \(g_0\) the equilibrium at \(\eta_B\) costs zero. For \(g_1\) the orbit with \(\dot y_4=1\) ending at \(\eta_*\) costs zero. Since the traces are bounded by Lemma~\ref{phase-waveform-estimates},
\[
 -c\e\le u_j(0,1)+\e\min_\eta b_j^\e(\eta)\le0
 \quad\Longrightarrow\quad u_j(0,1)=0 .
\]

Fix any effective minimizing start \(z\) and minimize the action from \(\eta+z/\e\) to \(\eta\). By \eqref{action-defect},
\[
 \frac{g_j(z)}{\e}+A_{1/\e}(\eta+z/\e,\eta)
 =\frac{g_j(z)+\beta(-z)}{\e}+O(1)=O(1).
\]
For this path, \eqref{residual} therefore gives
\[
 k(2r)+r^2+\psi_j(\langle\dot y_4\rangle)+\e\mathcal R=O(\e).
\]
Since \(k(2r)+r^2\) and the two remaining terms are nonnegative, Cauchy--Schwarz gives
\[
 r\to0,\qquad \e\mathcal R+\psi_j(\langle\dot y_4\rangle)\to0,\qquad
 |\langle\dot y_4\rangle-\langle J(y_0)\rangle|\le(2\e\mathcal R)^{1/2}\to0.
\]
Now \(0\le\langle J(y_0)\rangle\le1\) and the only zero of \(\psi_j\) in \([0,1]\) is \(j\). Hence
\[
 \langle\dot y_4\rangle\to j,\qquad
 \langle|J(y_0)-j|\rangle=|\langle J(y_0)\rangle-j|\to0.
\]
It follows that
\[
 |\langle b_0\rangle|^2\le
 4\|D\|_\infty^2\langle J(y_0)(1-J(y_0))\rangle
 \le4\|D\|_\infty^2\langle|J(y_0)-j|\rangle\to0 .
\]
The remaining means satisfy
\[
 |\langle\dot y\rangle|^2+
 |\langle\dot y_0\rangle-\langle b_0\rangle|^2+
 |\langle\dot y_2\rangle|^2\le2\e\mathcal R,\qquad
 \langle\dot y_3\rangle=2r .
\]
Since \(z=-\langle\dot\gamma\rangle\) is fixed, the unique minimizing starts in the base and full coordinates are, respectively,
\[
 (0_{32},0,0,0,-j),\qquad (0_{32},0,0,0,0,-j).
\]
At both starts \(Dg_j=0\) because \(k'(0)=\psi_j'(j)=0\). Lemma~\ref{supporting-momenta} gives \(D_xu_j(0,1)=0\) in both dimensions.

\smallskip\noindent\emph{The minimum for \(g_0\).}
For a fixed base path \(\gamma\), the optimal path from an initial lift \(s_1\) to \(y_1\) is straight. Choosing \(s_1\) to be a nearest integer gives
\[
 0\le\inf_{s_1\in\R}
 \left\{\varphi(\gamma(0))J(s_1)+\frac{(y_1-s_1)^2}{2\tau}\right\}
 \le\frac{\dist(y_1,\Z)^2}{2\tau}\le\e/8.
\]
Minimizing over the base path gives
\begin{equation}\label{lift-trace}
 0\le\widetilde b_j^\e(Y)-b_j^\e(\eta)+\varphi(\eta)J(y_1)
 \le\frac{\e}{2}\dist(y_1,\Z)^2\le\e/8.
\end{equation}
By \eqref{residual}, \(b_j^\e(\eta)\ge\varphi(\eta)-c\), hence
\(\widetilde b_j^\e(Y)\ge\varphi(\eta)(1-J(y_1))-c\ge-c\).
For \(g_0\) the equilibrium at \(\eta_B\) gives \(b_0^\e(\eta_B)=0\). Since \(\varphi(\eta_B)=c\) and \(J(1/2)=1\), \eqref{lift-trace} yields
\begin{equation}\label{fixed-minimum}
 -c\le\min_{\T^{37}}\widetilde b_0^\e
 \le\widetilde b_0^\e(Y_B)\le-c+\e/8 .
\end{equation}

\smallskip\noindent\emph{Oscillation at \(Y_*\).}
Since \(y_1=0\) at \(Y_*\), \eqref{lift-trace} gives \(\widetilde b_j^\e(Y_*)=b_j^\e(\eta_*)\).
The boundary term in \eqref{residual} saves \(c\) for a path starting at \(y=B,\ y_0=0\). Whether the cost of reaching \(\eta_*\) offsets this saving depends on the scale. We show that, for \(j=0,1\),
\begin{equation}\label{Elevels}
 \liminf_{\e\to0^+}\widetilde b_j^\e(Y_*)=-c,\qquad
 \limsup_{\e\to0^+}\widetilde b_j^\e(Y_*)=0 .
\end{equation}

The lower bound \(-c\) holds at all scales. The orbit at \(y_0=1/2\) gives \(b_1^\e(\eta_*)\le0\). For \(g_0\), wait at \((y,y_0,y_2)=(A,0,0)\) and move \(y_0\) linearly to \(1/2\) in the final \(\e^{-1/2}\) units. With \(\dot y_3=0,\ \dot y_4=J(y_0)\), we have \(\mathcal R=\sqrt\e/8\) and \(\langle\dot y_4\rangle\le\sqrt\e\). Thus
\[
 b_0^\e(\eta_*)\le \frac{\sqrt\e}{8}+\frac{\psi_0(\sqrt\e)}{\e}\longrightarrow0 .
\]

\smallskip\noindent\emph{Scales at which the trace tends to \(-c\).}
To approach the lower bound at \(\eta_*\), start at \(y=B,\ y_0=0\), where \(\varphi=c\). Choose
\[
 r=C_*\delta_i^7,\qquad \e=r^3,\qquad
 \rho\le r/2\quad\text{on the polygon from \(B\) to \(A\)}
\]
with \(C_*\) large by \eqref{tubes}. Keep \(y_0=0\) and take the small positive branch
\[
 J(y_2)=\frac{r-\rho(y)}{1-\rho(y)},\qquad b_3=r .
\]
Here \(J(y_2)\asymp r\), so \(|J'(y_2)|\asymp\sqrt r\) and
\[
 |D_y y_2|\le C|D\rho|/\sqrt r=O(\delta_i^{5/2}).
\]
The lifted polygon still has length \(O(1/r)\). At both ends \(y_2=y_{2,r}\) with \(J(y_{2,r})=r\).

Spend \(\e^{-3/4}/2\) units traversing the lifted polygon at constant speed, then the same time moving \(y_0\) linearly from \(0\) to \(1/2\) at \(y=A,\ y_2=y_{2,r}\), where \(D=0\). Wait before departure for \(g_0\) or after arrival for \(g_1\). Use the last unit to bring \(y_2\) linearly to zero. Throughout take \(\dot y_3=2r\), \(\dot y_4=J(y_0)\), translating the cyclic coordinates to end at \(\eta_*\).

Both squares involving \(b_3\) in \eqref{residual} vanish until the last unit, when \(0\le b_3\le r\). Since \(y_{2,r}^2=O(r)\), the travel times and the choice of waiting point give
\[
 \begin{aligned}
 \mathcal R&\le C\big((r^{-2}+1)\e^{3/4}+y_{2,r}^2+r^2\big)=O(r^{1/4}),\\
 |\langle\dot y_4\rangle-j|&\le \e(\e^{-3/4}+1)\le2\e^{1/4},\qquad
 [k(2r)+r^2]/\e=16r .
 \end{aligned}
\]
Therefore
\[
 0\le b_j^\e(\eta_*)+c
 \le 16r+Cr^{1/4}+\e^{-1}\exp\big(-1/(2\e^{1/4})\big)\longrightarrow0 .
\]

\smallskip\noindent\emph{Scales at which the trace tends to zero.}
Now take \(\e_i=2^{-13j_i}\). We show that a path ending at \(\eta_*\) cannot gain from a positive initial \(\varphi\). For cost at most one, \eqref{residual} gives
\[
 \mathcal R\le1+c,\qquad k(2r)+r^2\le(1+c)\e_i,\qquad
 |r|\le C\e_i^{1/4}=o(2^{-3j_i}).
\]
For the last bound, first \(r\to0\) and then \(k(2r)+r^2=16r^4\).
In the band \(|y_0|\le d\), \(b_3\ge\rho\). By \eqref{tubes},
\[
 b_3<2|r|\quad\Longrightarrow\quad
 \dist(y,\Gamma)<2^{1-j_i}\quad\Longrightarrow\quad
 \operatorname{lip}U(y)\le C2^{-7j_i}.
\]
For every interval \(I\) spent in the band, write \(\mathcal R(I)\) for its contribution to \(\mathcal R\). By \eqref{geo} and Cauchy--Schwarz,
\[
 \begin{aligned}
 \int_{I\cap\{b_3<2|r|\}}|(U\circ y)'|
     &\le C2^{-7j_i}\e_i^{-1/2}\|\dot y\|_2=O(2^{-j_i/2}),\\
 (|\dot y|^2+(b_3-r)^2)/2
     &\ge\tfrac12\rho|\dot y|\ge\tfrac12|(U\circ y)'|
                    \quad\text{on }I\cap\{b_3\ge2|r|\},\\
 \mathcal R(I)&\ge\tfrac12|\Delta_I U|-o(1).
 \end{aligned}
\]
If \(\varphi(\gamma(0))>0\), then \(U(y(0))>7c/2\) and \(|y_0(0)|<d/2\). Stop at the first time \(U=c\) or \(|y_0|=d\), and let \(I\) be the interval up to this time. In the first case,
\[
 \mathcal R(I)\ge\tfrac12(7c/2-c)-o(1)=5c/4-o(1).
\]
In the second case \(D=M_0\) on \(I\), so
\[
 \begin{aligned}
 \mathcal R(I)&\ge\tfrac12\int_I(\dot y_0+M_0\sin(2\pi y_0))^2\dd s\\
 &\ge2M_0\int_I\sin(2\pi y_0)\dot y_0\dd s
 \ge2M_0\int_{d/2}^d\sin(2\pi l)\dd l>2c .
 \end{aligned}
\]
The primitive vanishing at zero is even, so the bound holds for either exit. In both cases the cost exceeds \(\varphi(\gamma(0))\). Paths starting with \(\varphi=0\) have nonnegative cost. Hence \(b_j^{\e_i}(\eta_*)\ge0\) for large \(i\), proving \eqref{Elevels}.

\smallskip\noindent\emph{The limiting waveforms for \(g_0\).}
Since \(x=0\) and \(D_xu_j(0,1)=0\), \eqref{endpoint-function} and \eqref{physical-trace} give, for \(j=0,1\) and every \(R>0\),
\[
 \sup_{|a|\le R}|W_{g_j}^\e(a)-\widetilde b_j^\e([a])|\longrightarrow0 .
\]
Write \(\mathcal W_0(g_j)\) for the corresponding limit set. By Theorems~\ref{waveforms}\textup{(ii)} and~\ref{choice}\textup{(ii)}, it is a compact connected subset of \(C_0\). Its image under evaluation at \(Y_*\) is therefore an interval. By \eqref{Elevels},
\begin{equation}\label{trace-range}
 \{W(Y_*):W\in\mathcal W_0(g_j)\}=[-c,0]\qquad(j=0,1).
\end{equation}
For every \(W\in\mathcal W_0(g_0)\), \eqref{fixed-minimum} gives \(c(W)=W(Y_B)=-c\). Thus
\[
 \mathcal F=\{W+c:W\in\mathcal W_0(g_0)\}\subset C_0,\qquad
 \{f(Y_*):f\in\mathcal F\}=[0,c].
\]
Every member of \(\mathcal F\) has minimum zero. The interval gives \(|\mathcal F|\ge2^{\aleph_0}\), and restriction to a countable dense set gives the reverse inequality.

\smallskip\noindent\emph{Endpoint comparison for \(g_1\).}
Changing the endpoint of a minimizing path from \(\eta\) to \(\eta_*\) removes the terminal contribution \(\varphi(\eta)\). We show that this change increases the initial cost and the \(L_0\)-action by at most \(o(1)\) each.

For \(g_1\), the cost of a minimizing path is bounded. The estimates following \eqref{residual} give
\[
 \mathcal R=O(1),\quad r=o(1),\quad
 \langle b_3^2\rangle\le2r^2+4\e\mathcal R=o(1),\quad
 \langle1-J(y_0)\rangle=o(1).
\]
Choose \(s\in[\tau/4,\tau/2]\) with
\[
 (b_3^2+1-J(y_0))(s)\le4\langle b_3^2+1-J(y_0)\rangle=o(1).
\]
Since \(b_3\ge J(y_2)\), we have \(y_0(s)\to1/2\) and \(y_2(s)\to0\) on the circle.

On \(I=[s,\tau]\) take averages along the original path. In the first unit move to \((y_0,y_2)=(1/2,\widehat y_2)\), where \(J(\widehat y_2)=\langle b_3\rangle_I=o(1)\) and \(\widehat y_2\to0\). Keep these coordinates fixed while moving \(y\) at constant speed to a nearest lift of \(A\). During the last unit return \(y_2\) to zero. Set
\[
 \dot y_3=\langle\dot y_3\rangle_I,\qquad
 \dot y_4-J(y_0)=\langle\dot y_4-J(y_0)\rangle_I .
\]
The cost in \(y,y_0,y_2\) is \(O(|I|^{-1})\) on the middle segment and \(o(1)\) on the two end units, since \(b_0\to0\) as \(y_0\to1/2\). On the middle segment \(b_3=\langle b_3\rangle_I\), and on the end units \(b_3=o(1)\). Jensen's inequality gives
\[
 \begin{aligned}
 \int_{I,\rm new}[(\dot y_3-b_3)^2+b_3^2]\dd s
 &=|I|\big[(\langle\dot y_3\rangle_I-\langle b_3\rangle_I)^2
                  +\langle b_3\rangle_I^2\big]+o(1)\\
 &\le\int_{I,\rm old}[(\dot y_3-b_3)^2+b_3^2]\dd s+o(1),\\
 \int_{I,\rm new}(\dot y_4-J(y_0))^2\dd s
 &=|I|\langle\dot y_4-J(y_0)\rangle_I^2
 \le\int_{I,\rm old}(\dot y_4-J(y_0))^2\dd s .
 \end{aligned}
\]
The initial cost depends only on the two cyclic means. They satisfy
\[
 \langle\dot y_3\rangle_{\rm new}=\langle\dot y_3\rangle_{\rm old},\qquad
 \frac{\langle\dot y_4\rangle_{\rm new}-\langle\dot y_4\rangle_{\rm old}}{\e}
 =\int_I(J(y_0^{\rm new})-J(y_0^{\rm old}))\dd s\ge-o(1),
\]
since \(J(y_0^{\rm new})=1\) except on the first unit, where \(1-J(y_0^{\rm new})=o(1)\). Thus \(k(2r)\) is unchanged. By monotonicity and Lipschitz continuity of \(\psi_1\),
\[
 \frac{\psi_1(\langle\dot y_4\rangle_{\rm new})-
       \psi_1(\langle\dot y_4\rangle_{\rm old})}{\e}
 \le\frac{\Lip(\psi_1)}{\e}
   \big(\langle\dot y_4\rangle_{\rm old}-\langle\dot y_4\rangle_{\rm new}\big)_+=o(1).
\]
Translate the cyclic coordinates to end at \(\eta_*\). This preserves the velocities and the initial gauge. As \(\varphi(\eta_*)=0\), the comparison gives
\begin{equation}\label{cut}
 b_1^\e(\eta_*)\le b_1^\e(\eta)-\varphi(\eta)+o(1).
\end{equation}

\smallskip\noindent\emph{The action from \(\eta_*\).}
On the base torus define
\[
 \Phi(\eta)=\inf_{\substack{T>0,\ \gamma(0)=\eta_*\\\gamma(T)=\eta}}
              \int_0^T L_0(\gamma,\dot\gamma)\dd s .
\]
Appending a shortest segment at unit speed shows that \(\Phi\) is Lipschitz. We claim that
\[
 \Phi(\eta)=0\quad\text{on }\{b_3=0\}
 =\{y_0=1/2,\ y_2=0\}\cup\{y\in\Gamma,\ y_2=0\}.
\]
On the first set take \(\dot y_4=1\) and move \(y,y_3\) along shortest segments in time \(T\). Choosing \(T\) with the prescribed final \(y_4\) phase gives
\[
 \int_0^T L_0\dd s
 =\frac{\dist(y,A)^2+\dist(y_3,0)^2}{2T}\longrightarrow0 .
\]
For \(y\in\Gamma\), we can now move \(y_0\) from \(1/2\) to the target at fixed \(y,y_2,y_3\), taking \(\dot y_4=J(y_0)\). Choose the preceding \(y_4\) phase to offset this last displacement. Since \(\rho(y)=0\), the remaining cost is
\[
 \tfrac12\int(\dot y_0+D(y)\sin(2\pi y_0))^2\dd s .
\]
If \(D(y)=0\), move \(y_0\) arbitrarily slowly along the circle. Otherwise follow the drift \(\dot y_0=-D(y)\sin(2\pi y_0)\) on the side of the target. Leave the equilibrium \(1/2\), and reach \(0\) if needed, by linear segments of length \(\delta\) in one unit. Each costs \(O(\delta^2)\). Let \(\delta\downarrow0\).

\smallskip\begingroup\samepage\noindent\emph{The limiting waveforms for \(g_1\).}
By Lemma~\ref{phase-waveform-estimates}, every sequence of scales has a subsequence with \(b_1^{\e_k}\to v\) uniformly on \(\T^{36}\). Since \(D_xu_1(0,1)=0\), \eqref{physical-trace} and Theorem~\ref{waveforms}\textup{(ii)} imply that \(v\) is a corrector at zero for the base Lagrangian \(L\). Subtracting the boundary term gives a corrector \(w=v-\varphi\) for \(L_0\).
By \eqref{cut} and \(\varphi(\eta_*)=0\),
\[
 w(\eta)\ge w(\eta_*)=v(\eta_*)\qquad(\eta\in\T^{36}).
\]\par\endgroup
The stationary Lax--Oleinik formula at level zero gives, for every \(T>0\),
\begin{equation}\label{base-stationary}
 w(\eta)=\min_{\gamma(T)=\eta}
 \left\{w(\gamma(0))+\int_0^T L_0(\gamma,\dot\gamma)\dd s\right\}.
\end{equation}
Testing paths from \(\eta_*\) gives \(w(\eta)-w(\eta_*)\le\Phi(\eta)\).
Conversely, take a minimizer \(\gamma_T\) in \eqref{base-stationary}. Since \(2L_0\ge b_3^2\),
\[
 \int_0^T b_3(\gamma_T(s))^2\dd s
 \le 2\big[w(\eta)-w(\gamma_T(0))\big]\le2\osc w .
\]
Choose \(s_T\in[0,T/2]\) with \(b_3(\gamma_T(s_T))^2\le4\osc w/T\).
Every limit point of \(\gamma_T(s_T)\) lies in \(\{b_3=0\}\), so \(\Phi(\gamma_T(s_T))\to0\).
Following \(\gamma_T\) from \(s_T\) to \(T\) gives
\[
 \Phi(\eta)\le\Phi(\gamma_T(s_T))+\int_{s_T}^T L_0(\gamma_T,\dot\gamma_T)\dd s
 \le o(1)+w(\eta)-w(\eta_*).
\]
Thus \(v(\eta)-v(\eta_*)=\varphi(\eta)+\Phi(\eta)\) for every subsequential limit.
Relative compactness and \eqref{lift-trace} now yield, uniformly on \(\T^{37}\),
\[
 \widetilde b_1^\e(Y)-\widetilde b_1^\e(Y_*)
 \longrightarrow f_*(Y)
 :=\varphi(\eta)\cos^2(\pi y_1)+\Phi(\eta).
\]
Both terms are nonnegative and vanish at \(Y_*\). Hence every \(W\in\mathcal W_0(g_1)\) satisfies
\[
 c(W)=W(Y_*),\qquad W-c(W)=f_*\in C_0 .
\]
By \eqref{trace-range}, these heights fill \([-c,0]\).
\end{exampleproof}

\end{document}